\documentclass[11pt]{amsart}
\usepackage{latexsym,amssymb,amsmath,hyperref,comment}
\usepackage{mathtools}
\usepackage[noabbrev]{cleveref}
\usepackage{enumerate}
\usepackage{geometry}
\usepackage[justification=centering]{caption}
\usepackage{tikz}
\usepackage{arydshln}
\usepackage{multicol}
\usepackage{graphicx}
\usepackage{stackengine}
\usepackage{slashed}
\usepackage[normalem]{ulem}
\usetikzlibrary{cd}
\usetikzlibrary{graphs,positioning}

\newcommand{\eHSsmall}{\stackon[-4.5pt]{\^e}{\~{}}} % for the bibliography
\newcommand{\bigslant}[2]{{\raisebox{.2em}{$#1$}\left/\raisebox{-.2em}{$#2$}\right.}}

\usepackage{color,soul}

\hypersetup{
colorlinks=true,
linkcolor=blue,
filecolor=magenta,
urlcolor=teal,
citecolor=red
}
\usepackage{thmtools}
\numberwithin{equation}{section}
\declaretheorem[name=Theorem, numberlike=equation]{theorem}
\declaretheorem[name=Lemma, numberlike=equation]{lemma}
\declaretheorem[name=Corollary, numberlike=equation]{corollary}
\declaretheorem[name=Proposition, numberlike=equation]{proposition}
\declaretheorem[name=Conjecture, numberlike=equation]{conjecture}

\declaretheorem[name=Theorem, numbered=no]{theorem*}
\declaretheorem[name=Corollary, numbered=no]{corollary*}

\declaretheorem[name=Main Theorem, numbered=no]{mainthm*}
\declaretheorem[name=Conjecture, numbered=no]{conjecture*}
\declaretheorem[name=Acknowledgements, numbered=no]{acknowledgements*}

\declaretheorem[name=Definition, numberlike=equation, style=definition]{definition}
\declaretheorem[name=Question, numberlike=equation, style=definition]{question}
\declaretheorem[name=Question, numbered=no, style=definition]{question*}

\declaretheorem[name=Example, numberlike=equation, style=remark]{example}
\declaretheorem[name=Remark, numberlike=equation, style=remark]{remark}

\newtheorem*{mainthm}{Main Theorem}

\newenvironment{qexample}{
\begin{example}
\renewcommand{\qedsymbol}{$\lozenge$}
}{
\qed%
\end{example}
}

\renewcommand{\qedsymbol}{$\blacksquare$}
\newcommand{\init}{\mathrm{in}}
\DeclareMathOperator{\height}{ht}

\tikzcdset{
  every label/.append style = {
    font = \everymath\expandafter{\the\everymath\textstyle},
  },
}

\title[Applications of geometric vertex decomposition allowing substitution]{Applications of \\ geometric vertex decomposition allowing substitution}

\author{Mike Cummings}
\address[Mike Cummings]{Department of Combinatorics and Optimization, University of Waterloo, 200 University Avenue West, Waterloo, Ontario N2L 3G1, Canada}
\email{mike.cummings@uwaterloo.ca}

\author{Sergio Da Silva}
\address[Sergio Da Silva]{Department of Mathematics and Economics, Virginia State University, 1 Hayden
Drive, Petersburg, Virginia 23806, USA}
\email{sdasilva@vsu.edu smd322@cornell.edu}

\date{}

\begin{document}

\begin{abstract}
Generalizing a result of U. Nagel and T. R\"omer, P. Klein and J. Rajchgot showed that under mild hypotheses, a geometric vertex decomposition is the Gr\"obner-theoretic analogue of an elementary $G$-biliaison of height 1 in Gorenstein liaison.
In this paper, we generalize the notion of a geometric vertex decomposition to allow for non-squarefree degenerations, which correspond to elementary $G$-biliaisons of height greater than 1.
We then show that a homogeneous ideal that recursively admits such degenerations is $G$-linked to a complete intersection ideal, hence is \emph{glicci} and Cohen-Macaulay.

Using this notion, we obtain new families of graphs whose toric ideals are Cohen-Macaulay. We also consider applications to settings where non-reduced ideals arise, including certain monomial ideals and toric ideals of weighted oriented graphs, and we provide explicit families of ideals that are not geometrically vertex decomposable unless substitution is allowed.
\end{abstract}

\maketitle

\section{Introduction}

Geometric vertex decomposition, first introduced by Knutson, Miller and Yong in \cite{KMY}, is a generalization of vertex decomposability defined for simplicial complexes and their associated Stanley-Reisner ideals \cite{PB}. 
The decomposability of a polynomial ideal consists of a recursive sequence of ideals which mirror the definitions of the link and deletion for vertex decomposability. 

While the original instances of geometric vertex decomposition were used to study Schubert varieties, an important development Klein and Rajchgot \cite{KR}, generalizing results of Nagel and R\"omer \cite{NR}, established a connection to liaison theory. They showed that, under mild conditions, every geometric vertex decomposition defines an elementary $G$-biliaison of height $1$. Consequently, any homogeneous ideal which is geometrically vertex decomposable is also in the \underline{G}orenstein \underline{li}aison \underline{c}lass of a \underline{c}omplete \underline{i}ntersection (abbreviated \textbf{glicci}), and hence Cohen-Macaulay, providing a new constructive tool to study even liaison. 
Therefore, geometric vertex decomposability can be used to find glicci ideals, in addition to providing information about their Gr\"obner geometry.

This powerful result has contributed to the recent increase in active research on the topic. This includes the study of geometric vertex decomposability in the context of Hessenberg varieties \cite{CDSHR, DSH}, toric schemes \cite{BVTZ,CDSRVT,L}, Frobenius splitting \cite{DNGKRS}, Castelnuovo-Mumford regularity \cite{NRVT}, polarization \cite{FKRS}, star configurations \cite{CMGVT}, matrix Schubert varieties \cite{K}, and determinantal varieties in general \cite{KR}, just to name a few. 

Many of these works, as well as the present manuscript, are motivated by the following well-known open problem in liaison theory.
\begin{question*}[{\cite[Question 1.6]{KMMRNP}}]
    Is every arithmetically Cohen-Macaulay subscheme of $\mathbb P^n$ glicci?
\end{question*}

In \cite{MNglicci}, this question is further refined to reduced and non-reduced considerations. For instance, can a non-reduced subscheme be $G$-linked to a reduced one in finitely many steps \cite[Problem 1.2]{MNglicci}? Indeed, there are examples where every element of a CI-liaison class contains a non-reduced locus \cite{PU}, so making progress on these questions requires flexibility in considering non-radical ideals. For instance, non-reducedness must be considered for unions of fat points \cite[Section 3]{MNglicci}.

While geometric vertex decomposability works well in the context of reduced varieties, it has limited use in proving results about ideals which are not radical, and therefore has limited applications when considering general schemes. We introduce a new concept which generalizes geometric vertex decomposability to the non-reduced setting. 
Our main result is to show that a geometric vertex decomposition \emph{allowing substitution} yields an elementary $G$-biliaison of height $d \ge 1$, and that certain elementary $G$-biliaisons of height $d$ yield a geometric vertex decomposition allowing substitution. As a result, any homogeneous ideal which is decomposable allowing substitution is glicci and Cohen-Macaulay. Unlike the radical case in \cite{KR}, considerable treatment of the degenerate decomposition cases were needed to prove our main theorem. These subtleties are discussed in Remark \ref{remark on degenerate cases} and Section \ref{GVD and liaison}.

\begin{mainthm}[\Cref{cor: GVDsub => CM}]
Let $I\subset R=\mathbb{K}[x_1,\ldots,x_n]$ be a homogeneous ideal. If $I$ is geometrically vertex decomposable allowing substitution, then $I$ is glicci and $R/I$ is Cohen--Macaulay.
\end{mainthm}

We also introduce weakly geometric vertex decomposition allowing substitution, which generalizes the concept of weak decomposability in the radical setting, and also implies the glicci property. 
There is some nuance in how these four versions of geometric decomposability are related to each other, which we discuss in \Cref{relations between definitions}.

Just as most ideals are not radical, most ideals which are geometrically vertex decomposable allowing substitution are not geometrically vertex decomposable, as we show in Corollary \ref{cor: prob GVD}. In fact, an ideal is geometrically vertex decomposable allowing substitution if there is some substitution map that yields an ideal which is geometrically vertex decomposable. However, even in the monomial ideal setting, only a partial converse holds.
Underpinning both of these statements is the fact that geometric vertex decomposability is compatible under ring extensions by substitution maps.

\begin{theorem*}[\Cref{thm: extension GVD} and \Cref{lex-GVDsub and lex-vertex decomposable}]

Let $R=\mathbb{K}[x_1,\ldots,x_n]$ and $\psi_\alpha: R\rightarrow R$ be defined by $x_i \mapsto x_i^{\alpha_i}$ for $\alpha\in\mathbb{Z}_{>0}^n$. If $I\subseteq R$ is geometrically vertex decomposable allowing substitution, then so is the extension $\psi_\alpha(I)R$. 

Furthermore, for a homogeneous ideal $I \subseteq R$, if there is some $\psi_\alpha$ and lexicographic $<$ such that $I\subset \mathrm{Im}(\psi_\alpha)$ and $\psi_{\alpha}^{-1}(\init_<(I))$ is the Stanley--Reisner ideal of a $<$-compatibly vertex decomposable simplicial complex, then $I$ is glicci.
\end{theorem*}

The second statement is the substitution analogue of \cite[Proposition 2.14]{KR}, which says that an ideal $I$ is $<$-compatibly geometrically vertex decomposable if and only if $\init_<(I)$ is the Stanley-Reisner ideal of a $<$-compatibly vertex decomposable simplicial complex.

\subsection*{Outline}
After developing the geometric vertex decomposition theory in \Cref{GVD substitution} and its relation to liaison theory in \Cref{GVD <-> liaison}, we apply these results to the setting of toric ideals of graphs in \Cref{toric ideals of graphs}, which have a number of properties which make them amenable to geometric vertex decomposition (a combinatorial description for a universal Gr\"obner basis for instance). Studying the open liaison-theoretic questions in this setting is especially promising, using geometric vertex decomposability as a method to construct $G$-links. 
We provide in \Cref{nonGVD family} an infinite family of graphs that are not geometrically vertex decomposable but are when allowing substitution, showing that  we need the full generality presented in this paper to treat these questions. This requires the compatibility of geometric vertex decomposability in its various versions with tensor products, generalizing \cite[Theorem 2.9]{CDSRVT}, which we discuss in \Cref{tensors}. We also consider toric ideals of weighted oriented graphs and demonstrate examples which are geometrically vertex decomposability allowing substitution in \Cref{weighted toric ideals}. 
Finally, in \Cref{sec: squarefree}, we conclude with a brief treatment of the squarefree degeneration case, revisiting the work of \cite[Section 6]{CDSRVT}.

The Gr\"obner methods we discuss give a computational approach to Gorenstein liaison theory.
The first author and Van Tuyl \cite{CVT} wrote a \emph{Macaulay2} package GeometricDecomposability that implemented the notion of a geometric vertex decomposition and its recursive variants.
To conclude the present manuscript, in \Cref{GVD code updates}, we discuss some recent updates to the GeometricDecomposability package.
These updates include the implementation of substitution for geometric vertex decomposition, as well as improvements to the efficiency of the code.

\subsection*{Conventions on the underlying field}
Throughout we work with a polynomial ring in finitely many variables over a field $\mathbb K$.
For geometric vertex decomposition, liaison theory, and the other material discussed in \Cref{GVD substitution,GVD <-> liaison}, the field $\mathbb K$ can be chosen arbitrarily.
In \Cref{sec: CM Toric Ideals}, we take $\mathbb{K}$ to be algebraically closed, as required by the results that we cite.

\subsection*{Acknowledgements}
The idea of allowing substitution is due to Patricia Klein and Jenna Rajchgot, and we present here a modification of their original ideal (see \Cref{substitution nomenclature}). 
We thank them for sharing their idea, allowing us to include it here, and for helpful conversations.

Cummings is supported by NSERC Alexander Graham Bell CGS-D 588999-2024, a University of Waterloo President's Graduate Scholarship, and by Oliver Pechenik's NSERC Discovery Grant RGPIN-2021-02391. Da Silva's research is supported by NSF LEAPS-MPS Grant 2532757.

\subsection*{AI Disclosure}
AI tools were used only in proofreading preliminary versions of this manuscript.
All mathematical content and writing are due to the authors.

\section{Geometric vertex decomposition allowing substitution} \label{GVD substitution}

Geometric vertex decomposability of a polynomial ideal \cite{KR} can be thought of as a generalization of vertex decomposability for simplicial complexes \cite{PB}. One reason for studying geometric vertex decomposability is that it extends the liaison-theoretic properties achieved through vertex decomposability \cite{NR}.
In particular, any homogeneous ideal that is geometrically vertex decomposable is in the Gorenstein liaison class of a complete intersection, abbreviated {\em glicci}, providing a plethora of examples of glicci ideals, such as certain toric ideals of graphs \cite{CDSRVT} and determinantal ideals \cite{KR}.

In this section, we introduce an extended version of (weak) geometric vertex decomposability by allowing substitution. All of these versions of geometric vertex decomposability are enough to imply the glicci property, and hence the Cohen--Macaulay property, for homogeneous ideals. We will discuss in \Cref{GVD <-> liaison} these connections, as first introduced  in \cite{KR}.

We first need to broaden the technical machinery established in \cite{CDSRVT} and \cite{KR} for geometrically vertex decomposable ideals to the non-reduced setting, and after doing so, relate all of these notions of decomposability. We will also demonstrate that these variations allow us to cast a wider net in the classification of glicci ideals. We start with the established definition of geometrically vertex decomposable ideals and make alterations to this definition in subsequent subsections.

\subsection{Geometric vertex decomposition}

Let $\mathbb K$ be an arbitrary field and denote by $R = \mathbb K[\mathbf x]$ the polynomial ring in finitely many variables $\mathbf x=\{x_1,\ldots,x_n\}$.
Fix an indeterminate $y \in \mathbf x$.
Let $f \in R$ be a polynomial and write $f = \sum_{i=0}^d y^iq_i$ such that $y$ does not divide any term of any $q_i$ and $q_d$ is nonzero.
The {\bf initial $y$-form} of $f$ is $\init_y(f) \coloneqq y^dq_d$.
This differs from the definition of an initial term with respect to a monomial order as the initial $y$-form is not necessarily a monomial.
A monomial order $<$ on $R$ is $y$-compatible if taking initial terms commutes with taking initial $y$-forms, that is, if $\init_<(f) = \init_<(\init_y(f))$ for every $f \in R$.
If $I \subseteq R$ is an ideal, we denote by $\init_y(I)$ the ideal of initial $y$-forms of elements of $I$.
If $\mathcal G$ is a G\"obner basis of $I$ with respect to a $y$-compatible order, then $\init_y(I)$ is generated by the initial $y$-forms of the elements of $\mathcal G$.

Fix an ideal $I$ of $R$ and a $y$-compatible monomial order $<$.
We now introduce notation that we use throughout the remainder of this manuscript. Write the reduced Gr\"obner basis of $I$ with respect to $<$ as $\{ y^{d_i}q_i + r_i \mid i = 1, \ldots, s \}$ subject to the following conditions,
\begin{equation} 
    \label{usual gvd conditions}
    \text{for all } i , \quad 
    \begin{cases}
        y^{d_i} \text{ does not divide any term of } r_i, \text{ and,} \\
        y \text{ does not divide any term of any } q_i.
    \end{cases}
\end{equation}
The first condition is equivalent to requiring $\init_y(y^{d_i}q_i + r_i) = y^{d_i}q_i$ for all $i$.
Notice that when $d_i = 0$, this condition says that $r_i = 0$. 

\begin{definition}[{\cite[Theorem 2.1]{KMY}}]
    \label{one step gvd}
    Following the above notation, define ideals of $R$
    \begin{equation*}
        C_{y, I} = \langle q_i \mid 1\leq i\leq s\rangle
        \quad\text{and}\quad 
        N_{y, I} = \langle q_i \mid d_i = 0 \rangle.
    \end{equation*}
    We say that $I$ has a {\bf geometric vertex decomposition} with respect to $y$ if 
    \begin{equation*}
        \init_y(I) = C_{y, I} \cap (N_{y,I} + \langle y \rangle).
    \end{equation*}
\end{definition}

As noted in \cite[Section 2.2]{KR}, the above definition does not depend on the exact choice of $y$-compatible order.
A natural choice of a $y$-compatible order is a lexicographic order where $y$ is the greatest variable.
The equality of ideals in the above definition can be replaced by the following condition on the reduced Gr\"obner basis $\mathcal G$ of $I$, with respect to any $y$-compatible monomial order.

\begin{lemma}[{\cite[Lemma 2.6]{KR} and \cite[Theorem 2.1]{KMY}}] \label{one step gvd iff squarefree}
    An ideal $I$ of $R$ has a geometric vertex decomposition with respect to $y$ if and only if $y$ is squarefree in the reduced Gr\"obner basis for $I$ with respect to any $y$-compatible order.
\end{lemma}

We provide a proof of a generalization of this fact later in Proposition \ref{gvd with sub <-> GB form}. 
One of the contributions of Klein and Rajchgot's work \cite{KR} is the introduction of a recursive definition built from Knutson, Miller, and Yong's geometric vertex decompositions. 
This recursive definition is a generalization of the notion of a vertex decomposable simplicial complex, as in \cite[Proposition 2.9]{KR}.
Recall that an ideal $I$ of $R$ is {\bf unmixed} if all of its associated primes are of the same height. In particular, an ideal that is Cohen--Macaulay is necessarily unmixed.

\begin{definition}[{\cite[Definition 2.7]{KR}}]\label{def: regular GVD}
    An unmixed ideal $I \subseteq R$ is {\bf geometrically vertex decomposable} if:
    \begin{enumerate}[(i)]
        \item $I = R$ or $I$ is generated by a (possibly empty) subset of variables of $R$, or, 
        \item there exists some $y \in \mathbf x$ that yields a geometric vertex decomposition and the contractions of $C_{y, I}$ and $N_{y, I}$ to $\mathbb K[\mathbf x \setminus y]$ are both geometrically vertex decomposable.
    \end{enumerate}
    We maintain the convention from \cite{CDSRVT} that ideals of $\mathbb K$ are geometrically vertex decomposable.
\end{definition}

A geometrically vertex decomposable ideal is radical \cite[Proposition 2.10]{KR} and---if $I$ is also homogeneous---is in the same Gorenstein liaison class of a complete intersection, and hence is Cohen--Macaulay \cite[Theorem 4.4]{KR}.

Next we provide a characterization of geometrically vertex decomposable principal ideals using squarefree degenerations. This strengthens the cases considered in \cite[Lemma 2.6]{CDSRVT}.

\begin{proposition}\label{prop: GVD hypersurface}
    A principal ideal $\langle f \rangle \subseteq \mathbb K[\mathbf x]$ is geometrically vertex decomposable if and only if $\init_<(f)$ is squarefree with respect to some lexicographic order $<$.
\end{proposition}

\begin{proof}
    Let $I = \langle f \rangle$ be a geometrically vertex decomposable ideal in $\mathbb K[\mathbf x]$.
    Since $I$ is principal, the ideal $N_{y, I}$ will be zero for any choice of $y$.
    Similarly, since each $C_{-,-}$ is principal as well, it follows that every $N_{-,-}$ ideal encountered will be zero.
    Hence we need only induce an order from the geometric vertex decomposition of $I$, then of $C_{-, I}$, and so on.

    Since $I$ is geometrically vertex decomposable, we have a geometric vertex decomposition of $I$ with respect to some variable $y$. Since $N_{y,I}$ and $C_{y,I}$ do not depend on the choice of $y$-compatible order, we may choose any lexicographic order where $y$ is the greatest variable.
    By \Cref{one step gvd iff squarefree}, we write $f = r_1 + q_1 y$, where $r_1$ and $q_1$ are in $\mathbb K[\mathbf x \setminus y]$.
    Then $C_{y, I} = \langle q_1 \rangle$, so after inducting on the number of variables in the ring, there exists some lexicographic order $\prec$ on $\mathbb K[\mathbf x \setminus y]$ so that $\init_\prec(q_1)$ is squarefree.
    Extend this to a lexicographic order $<$ on $\mathbb K[\mathbf x]$ by setting $y$ as the greatest variable and all other variables ordered by $\prec$.
    It follows that $\init_<(f) = y \cdot \init_\prec(q_1)$, which is squarefree.

    For the other direction, suppose that $\init_<(f)$ is squarefree with respect to the lexicographic order $<$ and let $y$ be the greatest  variable with respect to $<$.
    We can write $f = r_1 + q_1 y$ as before.
    Then $\langle q_1y \rangle = \langle q_1 \rangle \cap ( \langle 0 \rangle + \langle y \rangle )$
    is a geometric vertex decomposition of $\langle f \rangle$ with respect to $y$.
    Moreover, $\init_<(q_1)$ is squarefree and does not involve $y$, so are done after inducting on $\dim(R)$.
    Since all of the above ideals are unmixed, we conclude that $\langle f \rangle$ is geometrically vertex decomposable.
\end{proof}

\subsection{Allowing substitutions}

In this section, we provide a generalization of a geometric vertex decomposition by considering the case of non-squarefree Gr\"obner degenerations. We start with two motivational examples to demonstrate the technique.

\begin{qexample}
Let $I=\langle xy^3+zy^2 \rangle \subset R=\mathbb{K}[x,y,z]$. Since $\init_<(xy^3+zy^2)$ is not squarefree for any choice of monomial order $<$ on $R$, the ideal $I$ is not geometrically vertex decomposable by Proposition \ref{prop: GVD hypersurface}. However, notice that $N_{y,I}=\langle 0\rangle$, $C_{y,I}=\langle x\rangle $ and $\init_y(I) = \langle xy^3\rangle.$ While it is not true that $\init_y(I) = C_{y,I}\cap (N_{y,I}+\langle y \rangle)$, it is true that $\init_y(I) = C_{y,I}\cap (N_{y,I}+\langle y^3 \rangle)$.
\end{qexample}

In this example, the generator had the form $y^dq+r$ with $\init_<(y^dq+r)=y^dq$ and $y$ divides $r$. 
In other words, because the ideal of initial $y$ forms only sees those terms with the highest order of $y$, lower powers of $y$ could appear in a term of the generator.
This leads us to the following definition:

\begin{definition}\label{def: GVD sub}
    Let $I \subseteq \mathbb K[\mathbf x]$ be an ideal.
    Fix a variable $y \in \mathbf x$ and a $y$-compatible monomial order $<$ on $\mathbb K[\mathbf x]$.
    Write the Gr\"obner basis of $I$ with respect to $<$ as
    \begin{equation*}
        \mathcal G = \left\{ y^{d_1}q_1 + r_1, \ldots, y^{d_s}q_s + r_s \right\} \\    
    \end{equation*}
    satisfying \eqref{usual gvd conditions}.
    Define ideals $C_{y, I} = \langle q_i \mid 1 \le i \le s \rangle$ and $N_{y, I} = \langle q_i \mid d_i = 0 \rangle$.
    We say that $I$ has a \textbf{geometric vertex decomposition allowing substitution} with respect to $y$ if there exists a positive integer $d$ such that
    \begin{equation*}
        \init_y(I) = C_{y, I} \cap (N_{y, I} + \langle y^d \rangle).
    \end{equation*}
\end{definition}

The next example suggests that all of the nonzero $d_i$ for $i=1,\ldots, s$ must be equal to a fixed $d$ for a geometric vertex decomposition allowing substitution to exist. We will prove this claim in the subsequent proposition.

\begin{qexample}
Let $I=\langle y^4z + xy^2,y^2w+z^2,y^2z^3+xz^2,wxz^2-z^5\rangle \subset \mathbb{K}[w,x,y,z]$. With respect to the $y$-compatible lexicographic monomial order defined by $y>w>x>z$, the given generators form a Gr\"obner basis.
We have $N_{y,I}=\langle wxz^2-z^5\rangle$, $C_{y,I}=\langle z,w\rangle $ and $\init_y(I) = \langle zy^4,wy^2,y^2z^3,wxz^2-z^5\rangle.$ But $\init_y(I) \neq C_{y,I}\cap (N_{y,I}+\langle y^d \rangle) = \langle y^dw,y^dz, wxz^2-z^5\rangle $ for any choice of $d$.
\end{qexample}

When $d=1$ in a geometric vertex decomposition allowing substitution, then we recover Definition \ref{def: regular GVD}. Therefore, the next result is a generalization of \Cref{one step gvd iff squarefree}, and follows as an adaptation of the proofs found in \cite{KR}.

\begin{proposition}
    \label{gvd with sub <-> GB form}
    An ideal $I \subseteq \mathbb K[\mathbf x]$ has a geometric vertex decomposition allowing substitution with respect to $y \in \mathbf x$ if and only if the reduced Gr\"obner basis of $I$ (with respect to any $y$-compatible monomial order) is of the form $\left\{ y^{d_i}q_i + r_i \mid 1\leq i\leq s\right\}$, satisfying \eqref{usual gvd conditions} and such that for all $i$, $d_i$ is either $0$ or some fixed positive integer $d$.
\end{proposition}

\begin{proof}
    This is a straightforward adaptation of the proofs of \cite[Lemmas 2.6 and 2.12]{KR}.
    Let $<$ be a $y$-compatible monomial order and suppose that we can write the reduced Gr\"obner basis for $I$ with respect to $<$ as 
    \[ 
        \mathcal G = \left\{ y^dq_1 + r_1, \ldots, y^dq_\ell + r_\ell , h_1, \ldots, h_m \right\} 
    \] 
    satisfying \eqref{usual gvd conditions} and such that $y$ does not divide any term of $h_i$ for each $i$.
    Then \cite[Theorem 2.1(a)]{KMY} yields that $\{ q_1, \ldots, q_\ell, h_1, \ldots, h_m \}$ and $\{ h_1, \ldots, h_m \}$ are Gr\"obner bases for $C_{y, I}$ and $N_{y, I}$, respectively, with respect to $<$.
    It follows that
    \begin{align*}
        C_{y,I} \cap \big( N_{y, I} + \langle y^d \rangle \big) 
        &= \langle q_1, \ldots, q_\ell, h_1, \ldots, h_m \rangle \cap \left( \langle h_1, \ldots, h_m \rangle + \langle y^d \rangle \right)
        \\
        &= \langle q_1, \ldots, q_\ell, h_1, \ldots, h_m \rangle \cap \langle y^d, h_1, \ldots, h_m \rangle  
        \\
        &= \langle y^dq_1, \ldots, y^dq_\ell, h_1, \ldots, h_m \rangle
        = \init_y(I),
    \end{align*}
    and hence $I$ has a geometric vertex decomposition allowing substitution with respect to $y$.

    On the other hand, suppose $I$ has a geometric vertex decomposition allowing substitution with respect to $y$.
    So there exists some integer $d > 0$ such that
    \begin{equation} \label{eqn: gvd with sub}
        \init_y(I) = C_{y, I} \cap \left( N_{y, I} + \langle y^d \rangle \right).
    \end{equation}
    Fix any $y$-compatible order $<$.
    Write the reduced Gr\"obner basis of $I$ with respect to $<$ as $\mathcal G = \left\{ y^{d_i}q_i + r_i \mid 1 \le i \le s \right\}$
    satisfying \eqref{usual gvd conditions}.
    We thus have that $\init_y(I) = \langle y^{d_i}q_i| 1\leq i\leq s \rangle$.
    Since $y^dq_i \in C_{y,I} \cap \left( N_{y, I} + \langle y^d \rangle \right)$ for each $i$, we have that $y^dq_i \in \init_y(I)$ too, by \Cref{eqn: gvd with sub}. 
    This implies that $d_i \le d$ for every $i$.
    Similarly, we must have that $y^{d_i}q_i \in \init_y(I)$ for every $i$, so the equality in \Cref{eqn: gvd with sub} now implies that $d \le d_i$ for all $i$.
    Hence $d_i = d$ for each $i$, as desired.
\end{proof} 

We will now summarize some basic results about geometric vertex decomposition allowing substitution. We start with a definition of degenerate decompositions allowing substitution.

\begin{definition}[{\cite[Section 2.2]{KR}}]
    \label{degeneracy}
We say the geometric vertex decomposition of $I$, possibly allowing substitution, is {\bf degenerate} if either $C_{y, I} = \langle 1 \rangle$ or $\sqrt{C_{y,I}} = \sqrt{N_{y,I}}$. Otherwise, we say the decomposition is {\bf nondegenerate}.
\end{definition}

Recall that the ring $R/I$ is {\bf equidimensional} if its minimal primes have the same height. This requirement is weaker than unmixedness since  unmixedness rules out the possibility of embedded primes, while equidimensionality does not. 

\begin{theorem}\label{thm: GVDsub properties}
Suppose that an ideal $I\subseteq R=\mathbb{K}[\mathbf x]$ has a geometric vertex decomposition allowing substitution with respect to $y \in \mathbf x$. That is, suppose that \( \init_y(I) = C_{y, I} \cap (N_{y, I} + \langle y^d \rangle) \) for some positive integer $d$. 
Let $<$ be a $y$-compatible term order on $R$.
Then:
\medskip 
\begin{enumerate}[(i)]
    \setlength\itemsep{0.5em}
    
    \item \label{GBs descend}
    Let $\left\{ y^{d_i}q_i + r_i \mid 1\leq i\leq s \right\}$  be a Gr\"obner basis for $I$ with respect to $<$ that satisfies \eqref{usual gvd conditions}. Then $\{y^{d_i}q_i\mid 1\leq i\leq s\}$, $\{q_i\mid 1\leq i\leq s\}$ and $\{q_i\mid d_i=0\}$ are Gr\"obner bases with respect to $<$ for $\init_y(I)$, $C_{y,I}$ and $N_{y,I}$ in $R$, respectively.
    
    \item \label{universal GB} If $\left\{ y^{d_i}q_i + r_i \mid 1\leq i\leq s \right\}$ is a universal Gr\"obner basis of $I$ (not necessarily reduced), then $\{q_i\mid 1\leq i\leq s\}$ and $\{q_i\mid d_i=0\}$ are universal Gr\"obner bases for the contractions of $C_{y,I}$ and $N_{y,I}$ to $\mathbb{K}[\mathbf x\setminus y]$, respectively.
    
    \item \label{distributivity of initial ideals over gvd}
    $\init_<(I) = \init_<(C_{y, I}) \cap (\init_<(N_{y, I}) + \langle y^d \rangle)$.

    \item 
    $\init_<(C_{y,I} + (N_{y,I} + \langle y^d \rangle )) = \init_<(C_{y, I}) + \langle y^d \rangle$.
    
    \item \label{height formula} 
    If $R/I$ is equidimensional and  $\init_y(I) = C_{y, I} \cap (N_{y, I} + \langle y^d \rangle)$ is nondegenerate, then $R/C_{y,I}$ is equidimensional and $\height(I) = \height(C_{y, I}) = \height(N_{y,I})+1$.
    
    \item  If $I$ is radical, then so is $N_{y, I}$.
\end{enumerate}
\end{theorem}

\begin{proof}
    The first statement is special case of \cite[Theorem 2.1(a)]{KMY}. The second statement follows from the arguments in \cite[Lemma 6.9]{CDSRVT}. Indeed, suppose towards a contradiction that there is some monomial order $<$ for which $\{q_i \mid 1\leq i\leq s\}$ is not a Gr\"obner basis of $C_{y,I}$ in $\mathbb{K}[\mathbf x\setminus y]$. Extend $<$ to a $y$-compatible monomial order $<_y$ on $R$ which first chooses terms with the highest degree in $y$ and breaks ties using $<$. By $(1)$, $\{q_i \mid 1\leq i\leq s\}$ is a Gr\"obner basis of $C_{y,I}$ with respect to $<_y$ in $R$. Therefore, its contraction to $\mathbb{K}[\mathbf x\setminus y]$ is a Gr\"obner basis with respect to $<$, a contradiction. The argument for $N_{y,I}$ is similar.
    
    Our argument for the third statement is a modification of the proof of \cite[Lemma 2.12]{KR}.
    Consider a Gr\"obner basis $\{ y^{d_i}q_i + r_i \}$ for $I$ as in part \eqref{GBs descend}.
    Because we have the inclusion $C_{y, I} \supseteq N_{y, I}$, we also have that $\init_<(C_{y, I}) \supseteq \init_<(N_{y, I})$, and so we apply the modular law for ideals to obtain
    \begin{align*}
        \init_<(C_{y, I}) \cap ( \init_<(N_{y, I}) + \langle y^d \rangle)
        &= \left( \init_<(C_{y, I}) \cap \init_<(N_{y, I}) \right) + \left( \init_<(C_{y, I}) \cap \langle y^d \rangle \right)
        \\
        &= \init_<(N_{y, I}) + \left( \init_<(C_{y, I})\cap \langle y^d \rangle \right).
    \end{align*}
    Then using part \eqref{GBs descend}, we see that 
    \begin{equation*}
        \init_<(C_{y, I}) \cap ( \init_<(N_{y, I}) + \langle y^d \rangle )
        = \langle \init_<(q_i) \mid d_i = 0 \rangle 
            + \left( \langle \init_<(q_i) \mid 1 \le i \le s \rangle \cap \langle y^d \rangle \right).
    \end{equation*}
    Since $y$ does not divide any term of any $q_i$ by \eqref{usual gvd conditions}, the intersection on the right-hand side is 
    \begin{equation*}
        \langle \init_<(q_i) \mid 1 \le i \le s \rangle \cap \langle y^d \rangle
        = \langle y^d \init_<(q_i) \mid 1 \le i \le s \rangle,
    \end{equation*}
    and hence,
    \begin{align*}
        \init_<(C_{y, I}) \cap ( \init_<(N_{y, I}) + \langle y^d \rangle )
        &= \langle \init_<(q_i) \mid d_i = 0 \rangle + \langle y^d \init_<(q_i) \mid 1 \le i \le s \rangle \\
        &= \langle y^{d_i}\init_<(q_i) \mid 1 \le i \le s \rangle 
        = \init_<(I),
    \end{align*}
    where we use the fact that $\{ y^{d_i}q_i + r_i \mid 1 \le i \le s \}$ is a Gr\"obner basis for $I$ with respect to $<$.
    
    The fourth statement is similar to that in \cite[Theorem 2.1(b)]{KMY}. Since  $N_{y, I} \subseteq C_{y, I}$, it follows that $C_{y,I} + (N_{y, I} + \langle y^d \rangle) = C_{y, I} + \langle y^d \rangle$. Because the generators of $C_{y,I}$ do not involve $y$, it follows that \[ \init_<(C_{y, I} + (N_{y, I} + \langle y^d \rangle)) = \init_<(C_{y, I} + \langle y^d \rangle) = \init_<(C_{y,I}) + \langle y^d \rangle. \] The fifth statement follows from \cite[Theorem 1.6]{DSNR}, since a nondegenerate geometric vertex decomposition allowing substitution is a special case of a nondegenerate \emph{KMY decomposition}. 
    
    The final statement follows from the first two paragraphs of the proof of \cite[Proposition 2.4]{KR}, which do not use the degenerate assumption.
\end{proof}

A geometric vertex decomposition becomes especially useful when it can be recursively applied to decompose an ideal. Requiring that the ideals in the decomposition be unmixed is necessary for the liaison-theoretic results found in \cite{KR}. We therefore require a similar setup so that geometric vertex decompositions allowing substitution define elementary $G$-biliasons, as we will see in Section \ref{GVD <-> liaison}.

\begin{definition} \label{recursive GVD sub}
    An unmixed ideal $I$ of $R$ is {\bf geometrically vertex decomposable allowing substitution} if $I = R$ or $\langle 0\rangle$, $I$ is generated by powers of indeterminates, or there is some $y \in \mathbf x$ that yields a geometric vertex decomposition allowing substitution 
    \begin{equation*}
        \init_y(I) = C_{y, I} \cap (N_{y, I} + \langle y^d \rangle),
    \end{equation*}
    satisfying the following:
    \begin{enumerate}[(i)]
        \item the contractions of both $C_{y, I}$ and $N_{y, I}$ to $\mathbb K[\mathbf x\setminus y]$ are geometrically vertex decomposable allowing substitution; and
        \item \label{degenerate case requires unmixed init} if the decomposition is degenerate, then $\init_y(I)$ is unmixed.
    \end{enumerate}
    We maintain the convention that ideals of $\mathbb K$ are geometrically vertex decomposable allowing substitution.
\end{definition}

\begin{remark} \label{remark on degenerate cases}
    The definition of a geometrically vertex decomposable ideal given in \Cref{def: regular GVD} does not include this additional unmixedness assumption on $\init_y(I)$ in the case of a degenerate decomposition.
    Notice that if the decomposition is degenerate with $C_{y, I} = \langle 1 \rangle$, then $\init_y(I) = N_{y, I} + \langle y^d \rangle$, so we claim that the ideal of initial $y$-forms is automatically unmixed because $N_{y, I}$ is. 
    Indeed, the result of \cite[Theorem 2.5]{HNTT} says that the associated primes of $\init_y(I)$ are of the form $P + \langle y^d \rangle$ for an associated prime $P$ of $N_{y, I}$. Since $y$ does not appear in a reduced Gr\"obner basis of  $N_{y, I}$, it does not appear in any associated prime.
    Hence the height of each $P + \langle y^d \rangle$ is exactly $\height(P)+1$.
    Because $N_{y, I}$ is geometrically vertex decomposable allowing substitution by assumption, each of its associated primes has the same height, and the claim follows.
    
    When the decomposition is degenerate with $\sqrt{C_{y, I}} = \sqrt{N_{y,I}}$, the unmixedness assumption then implies that $C_{y, I} = N_{y, I}$; see \Cref{degenerate unmixedness}.
    Without this stronger equality, in the liaison setting that we discuss in \Cref{GVD <-> liaison}, we do not know how to build $G$-links between $I$ and $C_{y, I}$. 
\end{remark}

We first show that Condition \eqref{degenerate case requires unmixed init} in \Cref{recursive GVD sub} holds, in the degenerate case, if and only if $C_{y, I} = N_{y, I}$.
After this lemma, we discuss special cases where \eqref{degenerate case requires unmixed init} holds automatically. In view of \Cref{recursive GVD sub} and the above remark, we need only think about the unmixedness of $\init_y(I)$ when the geometric vertex decomposition allowing substitution is degenerate with $\sqrt{C_{y,I}} = \sqrt{N_{y,I}}$.

\begin{lemma} \label{degenerate unmixedness}
    Suppose that an unmixed ideal $I \subseteq R$ has a degenerate geometric vertex decomposition allowing substitution $\init_y(I) = C_{y, I} \cap (N_{y, I} + \langle y^d \rangle)$ such that $N_{y, I}$ is unmixed and $\sqrt{C_{y,I}} = \sqrt{N_{y,I}}$.
    Then $C_{y, I} = N_{y, I}$ if and only if $\init_y(I)$ is unmixed.

    Moreover, when $\init_y(I)$ is unmixed, we have that $\init_y(I) = I = C_{y, I} = N_{y, I}$.
\end{lemma}

\begin{proof}
    We write $C = C_{y, I}$ and $N = N_{y, I}$.
    Suppose first that $C = N$. Then
    \begin{equation*}
        \init_y(I) 
        = C \cap (N + \langle y^d \rangle) 
        = N \cap (N + \langle y^d \rangle)
        = N,
    \end{equation*}
    so $\init_y(I)$ is unmixed because $N$ is unmixed.

    For the other direction, suppose that $\init_y(I)$ is unmixed and assume towards a contradiction that $C \neq N$.
    Consider irredundant primary decompositions of $C$ and $N$, say,
    \begin{equation*}
        C = P_1 \cap \cdots \cap P_m 
        \quad\text{and}\quad
        N = Q_1 \cap \cdots \cap Q_n.
    \end{equation*}
    Since $N$ is unmixed, its minimal primes are $\sqrt{Q_1}, \ldots, \sqrt{Q_n}$. Similarly, since the associated primes of $C$ are associated primes of $\init_y(I)$, we must have that $C$ is unmixed if $\init_y(I)$ is, so $\sqrt{P_1}, \ldots, \sqrt{P_m}$ are all minimal primes of $C$ (in fact, since $\sqrt{C}=\sqrt{N}$, we must have that $m=n$).
    Since $C \supsetneq N$, each primary ideal of $N$ must be contained in a unique primary ideal of $C$ (checked by localizing at a minimal prime for example), so there exists some $j$ such that for some $i$,
    \begin{equation*}
        P_i \supsetneq Q_j 
        \quad\text{and}\quad
        \sqrt{P_i} = \sqrt{Q_j}.
    \end{equation*}

    The equality $\sqrt{P_i} = \sqrt{Q_j}$ implies that $\height(P_i) = \height(Q_j) = \height(N)$.
    Then, since $y$ does not divide any term of any reduced Gr\"obner basis generator of $N$, it is a nonzero divisor on both $R/N$ and $R/Q_j$.
    So $\height(Q_j + \langle y^d \rangle) = 1 + \height(Q_j)$, and we also have 
    \begin{equation*}
        \sqrt{P_i} \subsetneq \sqrt{Q_j + \langle y^d \rangle}.
    \end{equation*}
    It then follows that $\sqrt{Q_j + \langle y^d \rangle}$ is a minimal prime of $\init_y(I)$ of height strictly greater than $\height(P_i)$, contradicting that $\init_y(I)$ is unmixed. 

    The last claim follows by noting that the equality $C_{y, I} = N_{y, I}$ implies that $y$ does not appear in the reduced Gr\"obner basis for $I$.
    So we get that $\init_y(I) = I$ and, by definition of $C_{y, I}$ and $N_{y, I}$, that $I = C_{y, I} = N_{y, I}$.
\end{proof}

The next result shows that when considering monomial ideals or geometric vertex decomposability without substitution, we need not worry about the $\init_y(I)$ unmixedness condition. In particular, Definition \ref{recursive GVD sub} does generalize Definition \ref{def: regular GVD}, even for degenerate cases.

\begin{lemma} \label{degenerate unmixed automatically holds} 
    Suppose that $I \subseteq R$ is an unmixed ideal with a geometric vertex decomposition allowing substitution
    \begin{equation*}
        \init_y(I) = C_{y, I} \cap (N_{y, I} + \langle y^d \rangle).
    \end{equation*}
    The ideal of initial $y$-forms $\init_y(I)$ is unmixed if any of the following occurs:
    \begin{enumerate}[(i)]
        \item \label{degen-unmixed -- monomial} $I$ is a monomial ideal;
        \item $I$ is principal;
        \item $C_{y, I} = \langle 1 \rangle$;
        \item \label{degen case with C=N} $C_{y,I} = N_{y,I}$ and $N_{y,I}$ is unmixed;
        \item \label{degen case with sqrt(C)=sqrt(N)} $\sqrt{C_{y, I}} = \sqrt{N_{y, I}}$ and $N_{y, I}$ is both radical and unmixed.
    \end{enumerate}
\end{lemma}

\begin{proof}
    \begin{enumerate}[(i)]        
        \item 
        If $I$ is a monomial ideal, then $\init_y(I) = I$ and $\init_y(I)$ is unmixed because $I$ is.
        
        \item 
        If $I$ is principal, then either $\init_y(I) = \langle 1 \rangle$, which is unmixed, or $\init_y(I)$ is principal.
        Any associated prime of a hypersurface has height 1, which means that $\init_y(I)$ is unmixed.

        \item 
        See \Cref{remark on degenerate cases}.
        
        \item 
        Since $C_{y, I}=N_{y, I}$, we have $\init_y(I) = N_{y,I}$, so $\init_y(I)$ is unmixed if $N_{y,I}$ is.
        
        \item 
        If $N_{y, I} = \sqrt{N_{y, I}}$, then from the inclusions $N_{y, I} \subseteq C_{y, I} \subseteq \sqrt {C_{y, I}} = \sqrt{N_{y, I}}$ it follows that $N_{y, I} = C_{y, I}$, and we apply the previous case.
        \qedhere
    \end{enumerate}
\end{proof}

We will now consider three examples. The first shows that it is possible to have $\sqrt{C_{y,I}} = \sqrt{N_{y,I}}$ without $C_{y,I} = N_{y,I}$ for a non-radical ideal $I$, unlike the radical case \cite[Proposition 2.4]{KR}. The ideal in this case is not unmixed. One might hope that if both $N_{y,I}$ and $C_{y,I}$ are geometrically vertex decomposable allowing substitution, then perhaps this can guarantee that $C_{y,I} = N_{y,I}$. In this situation, perhaps both $N_{y,I}$ and $C_{y,I}$ have similar decompositions (for instance, are $<$-compatibly decomposable for some fixed monomial order $<$). The second example shows that this is also not true. We produce two ideals $N$ and $C$ which are geometrically vertex decomposable, but with respect to different orders. The final example shows that we cannot use the Cohen-Macaulay property of $N_{y,I}$ and $C_{y,I}$ to conclude that $C_{y,I}=N_{y,I}$. Therefore, any result to this effect will require the use of the algebraic structure coming from the geometric vertex decomposability allowing substitution of $C_{y,I}$ or $N_{y,I}$.

\begin{qexample}\label{ex: degenerate cases}
    \begin{enumerate}[(a)]
        \item 
        Define the following ideal\footnote{This is the ideal $C_{e_2, I_{\mathcal D_1}}$, where $I_{\mathcal D_1}$ is from \cite[Example 4.18]{BKLO}.
        }
        of $\mathbb K[t, u, v, w, x, y, z]$,
        \begin{equation*}
            I = \langle 
                yxz^2 - uvtw ,~ 
                x^3z^6 ,~
                uvx^2z^4 ,~
                u^2v^2xz^2 ,~
                v^3x^3
            \rangle.
        \end{equation*}
        The given generators form a $y$-compatible Gr\"obner basis for $I$.
        From this, we obtain a geometric vertex decomposition with 
        \begin{equation*}
            C_{y, I} 
            = \langle 
                xz^2 ,~
                x^3z^6 ,~
                uvx^2z^4 ,~
                u^2v^2xz^2 ,~
                v^3x^3
            \rangle
            = \langle xz^2 ,~ v^3x^3 \rangle 
        \end{equation*}
        and
        \begin{equation*}
            N_{y, I} 
            = \langle 
                x^3z^6 ,~
                uvx^2z^4 ,~
                u^2v^2xz^2 ,~
                v^3x^3
            \rangle.
        \end{equation*}
        It is clear that $\sqrt{C_{y, I}} = \langle xz, vx \rangle = \sqrt{N_{y, I}}$ but $C_{y, I} \neq N_{y, I}$.
        However, notice that $I$ is neither Cohen--Macaulay nor unmixed; one can check (e.g., in \emph{Macaulay2} \cite{M2}) that it has associated primes of heights 2, 3, and 4.
    
        \item 
        Now define ideals $N \subseteq C$ of $R = \mathbb K[x, y, z, w]$ as follows:
        \begin{equation*}
            N = \langle x^2y , y^2z^2 , xz^2 \rangle
            \quad\text{and}\quad
            C = \langle xy , yz^2 , xz \rangle.
        \end{equation*}
        Both of these ideals are geometrically vertex decomposable allowing substitution.
        For $N$, we can (only) decompose with respect to $z$, and this yields $C_{z, N} = \langle x, y^2 \rangle$ and $N_{z, N} = \langle x^2y \rangle$.
        The ideal $C_{z, N}$ is geometrically vertex decomposable allowing substitution by definition, and the decomposability of $N_{z,N}$ is easy to check (the result also holds from  \Cref{hypersurface gvd up to sub} since the ideal is principal).
        A similar argument shows that $C$ is geometrically vertex decomposable allowing substitution, but that $y$ cannot be the variable chosen for the first decomposition.

        Moreover, notice that $\sqrt N = \sqrt C = \langle xy, xz, yz \rangle$, and each is Cohen-Macaulay. However we are not aware of an unmixed ideal $I \subseteq R$ for which $C = C_{w, I}$ and $N = N_{w, I}$.

        \item
        Consider $I=\langle z^4, xz^2, xy+z^2, x^2\rangle \subset R = \mathbb K[x, y, z]$. With respect to a $y$-compatible order, we have:
        \begin{equation*}
            N_{y,I} = \langle z^4,xz^2,x^2\rangle
            \quad\text{and}\quad
            C_{y,I} = \langle x, z^4 \rangle.
        \end{equation*}
        The ideals $I$, $C_{y,I}$ and $N_{y,I}$ all have the same radical, are homogeneous and Cohen-Macaulay, and $C_{y,I}$ is geometrically vertex decomposable allowing substitution (although $N_{y,I}$ is not). 
    \end{enumerate}
\end{qexample}

One takeaway from these examples is that it may be possible to remove  Condition \eqref{degenerate case requires unmixed init} from \Cref{recursive GVD sub}.
The exact statement of what we hope for is as follows, and we leave it open for future work.

\begin{question}\label{question: degenerate}
    Suppose that we modify \Cref{recursive GVD sub} by removing the Condition \eqref{degenerate case requires unmixed init}. 
    Let $I \subseteq R$ be unmixed and assume there is a variable $y$ that yields a geometric vertex decomposition allowing substitution
    \begin{equation*}
        \init_y(I) = C_{y, I} \cap (N_{y, I} + \langle y^d \rangle)
    \end{equation*}
    such that 
    \begin{enumerate}[(a)]
        \item this decomposition is degenerate with $\sqrt{C_{y, I}} = \sqrt{N_{y, I}}$, and,
        \item $C_{y, I}$ and $N_{y, I}$ satisfy this modified version of \Cref{recursive GVD sub}.
    \end{enumerate}
    Does this guarantee that $C_{y, I} = N_{y, I}$?
\end{question}

To conclude this subsection we prove a result that, when combined with Proposition \ref{prop: GVD hypersurface}, provides a complete characterization of the geometric vertex decomposability for principal ideals.

\begin{theorem}
    \label{hypersurface gvd up to sub}
    Every principal ideal $\langle f \rangle \subseteq \mathbb K[\mathbf x] $ is geometrically vertex decomposable allowing substitution.
\end{theorem}

\begin{proof}
    Consider the principal ideal defined by $\langle f \rangle \subseteq \mathbb K[\mathbf x]$.
    Note that we do not require that $f$ be homogeneous.
    Pick a variable $y \in \mathbf x$ and write 
    $f = qy^d + r$
    satisfying \eqref{usual gvd conditions}; that is, $q \in \mathbb K[\mathbf x \setminus y]$.
    Then $\langle qy^d \rangle = \langle q \rangle \cap (\langle 0 \rangle + \langle y^d \rangle)$
    is a geometric vertex decomposition allowing substitution of $I$ with respect to $y$.
    Also $C_{y, I} = \langle q \rangle \subseteq \mathbb K[\mathbf x \setminus y]$ is principal, so we are done after inducting over the number of variables in the ring.
\end{proof}

\begin{remark} \label{substitution nomenclature}
    As an immediate corollary to Proposition \ref{gvd with sub <-> GB form}, in the special case that all generators of a reduced Gr\"obner basis for $I$ have only one term involving $y^d$ (the same $d$ for all generators) and no other terms involving $y$, then we can replace $y^d$ with $z$ and do the regular geometric vertex decomposition process (without substitution). Indeed, suppose $I \subseteq \mathbb K[\mathbf x]$ has a Gr\"obner basis given by $\{ q_iy^{d} + r_i |1\leq i\leq s\}$ with respect to a $y$-compatible order such that $y$ does not divide any term of $q_i$ and $r_i$ for all $i$. Then $I$ has a geometric vertex decomposition allowing substitution with respect to $y$ if and only if $\langle q_iz + r_i|1\leq i\leq s \rangle \subseteq \mathbb K[z \cup (\mathbf x \setminus y)]$ has a geometric vertex decomposition with respect to $z$.
    
    This was the original version of substitution envisioned by Klein and Rajchgot, and we thank them for this idea on how to expand the definition of geometric vertex decomposition. In Definition \ref{def: GVD sub}, however, we allow for $y$ to appear in $r_i$. This does not allow for an outright substitution of the variables, but it does allow for greater generality, leading to broader statements like Theorem \ref{hypersurface gvd up to sub}.
\end{remark}

\subsection{Weakly Decomposable Ideals}

While introducing yet another version of decomposability at this point may seem an unnecessary exercise, as we will see later, these small distinctions will be essential in proving that certain families of ideals are Cohen--Macaulay and glicci. To avoid overloading this section with small technical results, we start with a definition and a brief summary of implications. We then relate all of these notions of a geometric vertex decomposition.

\begin{definition} \label{def: weak GVDsub}
    An unmixed ideal $I$ of $R$ is {\bf weakly geometrically vertex decomposable allowing substitution} if $I$ is unital, generated by a (possibly empty) subset of powers of variables, or if $I$ has a geometric vertex decomposition allowing substitution with respect to a choice of variable $y$ such that:
    \begin{enumerate}[(i)]
        \item if the decomposition is degenerate, then $\init_y(I)$ is unmixed and the contraction of $N_{y, I}$ to $\mathbb K[\mathbf x \setminus y]$ is weakly geometrically vertex decomposable allowing substitution, or

        \item if the decomposition is nondegenerate, then $N_{y, I}$ is radical and Cohen--Macaulay and the contraction of $C_{y, I}$ to $\mathbb K[\mathbf x \setminus y]$ is weakly geometrically vertex decomposable allowing substitution.
    \end{enumerate}  
We make the same convention that ideals of $\mathbb K$ are weakly geometrically vertex decomposable.
\end{definition}

This definition slightly generalizes the definition in \cite[Definition 4.6]{KR} by changing the ``geometric vertex decomposition" to ``geometric vertex decomposition allowing substitution". This subtlety however allows for the possibility of non-radical ideals being weakly geometrically vertex decomposable allowing substitution. 

\begin{qexample}
Consider the ideal $I = \langle x^2y^2, w^2z^2 \rangle \subset\mathbb{K}[w,x,y,z]$. This ideal is geometrically vertex decomposable allowing substitution but \emph{not} weakly geometrically vertex decomposable allowing substitution. 

Without loss of generality, consider the lexicographic order defined by $y > x > z > w$, and compute that 
\begin{equation*}
    C_{y,I} = \langle x^2,w^2z^2\rangle
    \quad\text{and}\quad
    N_{y,I}=\langle w^2z^2\rangle
\end{equation*}
give rise to a nondegenerate geometric vertex decomposition allowing substitution. We immediately see that $N_{y,I}$ is not radical, and therefore $I$ is not weakly geometrically vertex decomposable allowing substitution. On the other hand, it is easy to check that both $C_{y,I}$ and $N_{y,I}$ are geometrically vertex decomposable allowing substitution.
\end{qexample}

\begin{qexample}
Consider the ideal $I = \langle x^2y^2, wz \rangle \subset\mathbb{K}[w,x,y,z]$. This ideal is both geometrically vertex decomposable allowing substitution and weakly geometrically vertex decomposable allowing substitution. Starting again with a $y$-compatible monomial order, we have \[C_{y,I} = \langle x^2,wz\rangle, \hspace{5mm} N_{y,I}=\langle wz\rangle.\]

We immediately see that $N_{y,I}$ is radical and Cohen--Macaulay. It is not difficult to see that the contraction of $C_{y,I}$ to $\mathbb{K}[w,x,z]$ is weakly geometrically vertex decomposable allowing substitution, using an $x$-compatible monomial order.  Similarly, it is straightforward to see that both $C_{y,I}$ and $N_{y,I}$ are geometrically vertex decomposable allowing substitution, showing that $I$ is too. 
\end{qexample}

\begin{qexample} \label{wGVDsub and not GVDsub}
    Finally, consider the following ideal of $\mathbb K[a, w, x, y, z]$,
    \begin{equation*}
        I = \langle a^2w,a^2x,a^2y,a^2z,xz-zw,y^2-zw,xy-yw,yw^2-z^2,xw^2-yz,x^2w-yz \rangle.
    \end{equation*}
    Then $I$ is Cohen--Macaulay but is neither radical nor geometrically vertex decomposable allowing substitution.
    Yet it \emph{is} weakly geometrically vertex decomposable allowing substitution. 
    To see this, take any $a$-compatible order so that 
    \[C_{a,I} = \langle w,x,y,z \rangle, \hspace{5mm} N_{a,I} = \langle xz-zw,y^2-zw,xy-yw,yw^2-z^2,xw^2-yz,x^2w-yz\rangle,\]
    define a nondegenerate geometric vertex decomposition allowing substitution.
    One can check (for instance, in {\em Macaulay2} \cite{M2}) that $N_{a,I}$ is both Cohen--Macaulay and radical. 
    Since $C_{a,I}$ is an ideal of indeterminates, $I$ is weakly geometrically vertex decomposable allowing substitution. 
    
    On the other hand, the variables $x,y,z$ and $w$ do not define a geometric vertex decomposition allowing substitution for $I$, therefore, we must use an $a$-compatible order as the first step in any potential geometric vertex decomposition allowing substitution. 
    The ideal $N_{a,I}$ however is not geometrically vertex decomposable allowing substitution; one can check that none of $x,y,z,w$ define a decomposition. 
    Similarly, $I$ is not weakly geometrically vertex decomposable (without substitution), since we needed substitution for the first decomposition. 
\end{qexample}

These three examples demonstrates the subtleties with the definition of weakly geometrically vertex decomposable ideals allowing substitution. We now provide some results to make the implications between these definitions clear. 

In the following proposition, when we say ``all $N_{-,-}$ ideals in \Cref{def: weak GVDsub} are radical,'' we mean that each $N_{-,-}$ encountered in the recursion of \Cref{def: weak GVDsub} is radical.
 
\begin{proposition}\label{prop: GVDsub => weak GVDsub}
Let $I\subset \mathbb{K}[\mathbf x]$. If $I$ is geometrically vertex decomposable allowing substitution and all $N_{-,-}$ ideals in Definition \ref{def: weak GVDsub} are radical, then $I$ is weakly geometrically vertex decomposable allowing substitution.
\end{proposition}
\begin{proof}
It is clear that at each step we have a geometric vertex decomposition allowing substitution, and that the necessary $N_{-,-}$ ideals are radical by assumption. The Cohen--Macaulay property follows from Corollary \ref{cor: GVDsub => CM}. We get the result by following a similar induction argument to the proof of \cite[Corollary 4.7]{KR}.   
\end{proof}

The next lemma follows immediately from \cite[Definition 4.6]{KR}, Definition \ref{def: weak GVDsub}, and, for the unmixedness of $\init_y(I)$ in the degenerate case, \Cref{degenerate unmixed automatically holds}\eqref{degen case with sqrt(C)=sqrt(N)}.

\begin{lemma}\label{lem: weak GVD --> weak GVDsub}
An ideal $I\subset \mathbb{K}[\mathbf x]$ that is weakly geometrically vertex decomposable is also weakly geometrically vertex decomposable allowing substitution.
\end{lemma}

\begin{remark}\label{rem: GVDsub radical}
It is worth noting that an ideal that is radical and weakly geometrically vertex decomposable allowing substitution is not necessarily weakly geometrically vertex decomposable (without substitution).  
The ideal $\langle x^2-y^2\rangle \subset \mathbb{K}[x,y]$ is such an example.
\end{remark}

\subsection{Comparing definitions} \label{relations between definitions}

Given the subtleties in the various definitions of geometric vertex decomposition, in this section we summarize some basic implications between these different notions.

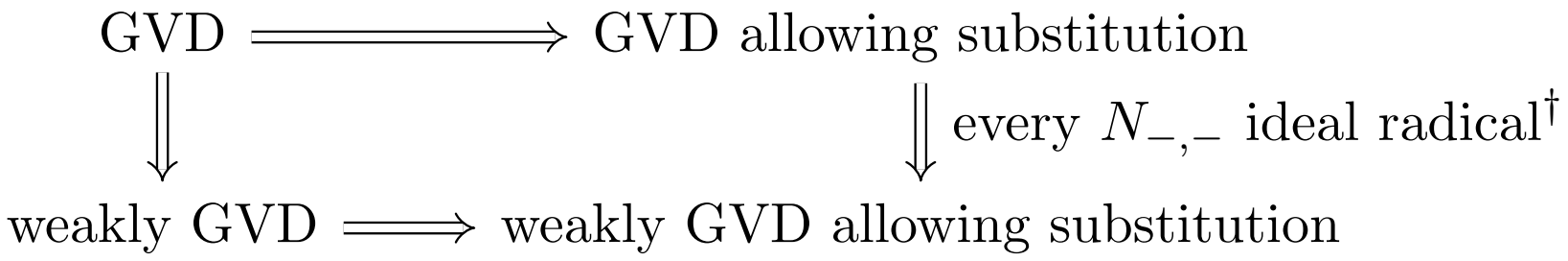
\begin{figure}[ht!] \label{fig: GVD implications}    
    \begin{tikzcd}
        \text{GVD} \arrow[r, Rightarrow] \arrow[d, Rightarrow] & \text{GVD allowing substitution} \arrow[d, "\text{ every } N_{-,-} \text{ ideal radical}^\dagger"{pos=0.4}, Rightarrow] \\
         \text{weakly GVD} \arrow[r, Rightarrow]          & \text{weakly GVD allowing substitution}
    \end{tikzcd}
    \caption{%
        Relationship between variants of geometric vertex decomposability. \\
        {\small
        $^\dagger$Each $N_{-,-}$ ideal encountered in the recursion of Definition \ref{def: weak GVDsub} is radical.
        }
    }
\end{figure}

\begin{theorem}\label{thm: implications}
Let $I\subset \mathbb{K}[\mathbf x]$ be an ideal. Then,
\begin{enumerate}[(i)]
    \item If $I$ is geometrically vertex decomposable, then $I$ is geometrically vertex decomposable allowing substitution and weakly geometrically vertex decomposable.
    \item If $I$ is weakly geometrically vertex decomposable, then it is weakly geometrically vertex decomposable allowing substitution.
    \item If $I$ is geometrically vertex decomposable allowing substitution and all $N_{-,-}$ ideals in Definition \ref{def: weak GVDsub} are radical, then $I$ is weakly geometrically vertex decomposable allowing substitution. 
\end{enumerate}
\end{theorem}
\begin{proof}
The first two claims are clear from Definition \ref{def: GVD sub}, Lemma \ref{lem: weak GVD --> weak GVDsub} and \cite[Corollary 4.7]{KR}. The third claim is the content of Proposition \ref{prop: GVDsub => weak GVDsub}.
\end{proof}

\begin{remark}
An ideal which is (weakly) geometrically vertex decomposable allowing substitution need not be radical, so \cite[Proposition 2.10]{KR} and \cite[Corollary 4.8]{KR} do not generalize to this setting.
\end{remark}

Being (weakly) geometrically vertex decomposable allowing substitution and radical is not sufficient for an ideal to be (weakly) geometrically vertex decomposable (see Remark \ref{rem: GVDsub radical} for example). For monomial ideals however, when the ideal is radical, these two definitions do coincide. 

\begin{theorem}
Let $I\subset \mathbb{K}[\mathbf x]$ be a monomial ideal that is (weakly) geometrically vertex decomposable allowing substitution.
Then $I$ is (weakly) geometrically vertex decomposable if and only if $I$ is squarefree.
\end{theorem}

\begin{proof}
    If $I$ is geometrically vertex decomposable, then it is radical by \cite[Proposition 2.10]{KR} and hence squarefree.
    In the opposite direction, suppose that $I$ is geometrically vertex decomposable allowing substitution and squarefree.
    Since a monomial generating set is a (universal) Gr\"obner basis, the squarefree assumption says that each geometric vertex decomposition allowing substitution, as in \Cref{def: GVD sub}, occurs with $d=1$.
    This is equivalent to each decomposition being a geometric vertex decomposition (without substitution), so the desired result holds.
    A similar argument holds for weakly geometrically vertex decomposable by using \cite[Corollary 4.8]{KR}.
\end{proof}

\subsection{Lexicographically compatible geometric vertex decomposability}\label{sec: compatible GVD}

To conclude this section, we briefly discuss a generalization of \cite[Definition 2.11]{KR} that restricts the variable used in a geometric vertex decomposition allowing substitution in \Cref{recursive GVD sub}.

\begin{definition} \label{lex GVDsub}
    Let $I \subseteq R$ be an ideal and $<$ a lexicographic monomial order on $R$.
    We say that $I$ is \textbf{$<$-compatibly geometrically vertex decomposable allowing substitution} if it satisfies \Cref{recursive GVD sub} subject to the following additional constraints:
    \begin{enumerate}[(i)]
        \item the variable $y \in \mathbf x$ that gives rise to the geometric vertex decomposition allowing substitution is the greatest with respect to $<$, and,
        \item the contractions of both $C_{y, I}$ and $N_{y, I}$ to $\mathbb K[\mathbf x \setminus y]$ are $<_y$-compatibly geometrically vertex decomposable allowing substitution, where $<_y$ is the order on $\mathbb K[\mathbf x \setminus y]$ induced by $<$.
    \end{enumerate}
\end{definition}

\begin{qexample}
    Consider the ideal $I = \langle y(zs - x^2) , ywr , wr(z^2 + zx + wr + s^2) \rangle \subseteq \mathbb K[x,y,z, w,r,s]$.
    It was shown in \cite[Example 2.16]{KR} that $I$ is not $<$-compatibly geometrically vertex decomposable allowing substitution, yet we will show that it is $<$-compatibly geometrically vertex decomposable allowing substitution.

    Take any lexicographic ordering where $y$ is the greatest variable.
    Then,
    \begin{equation*}
        C_{y, I}
        = \langle wr, zs-x^2 \rangle 
        \quad\text{and}\quad
        N_{y, I} = \langle rw(xz + z^2 + wr + s^2) \rangle.
    \end{equation*}
    It is easy to check that $C_{y, I}$ is $<$-compatibly geometrically vertex decomposable allowing substitution (which also follows from  \Cref{thm: tensorproduct} which says that it suffices to consider  $\langle wr \rangle$ and $\langle zs-x^2  \rangle$ independently). The result now follows from \Cref{hypersurface gvd up to sub} and noting that the proof of this result does not depend on any order.
\end{qexample}

It was shown in \cite[Proposition 2.14]{KR} that an ideal $I$ is $<$-compatibly geometrically vertex decomposable if and only if the Stanley-Reisner complex of $\init_<(I)$ is $<$-compatibly vertex decomposable. It is natural to ask whether a similar result holds if we allow substitution. 

For any $\alpha = (\alpha_1, \ldots, \alpha_n) \in \mathbb Z^n_{> 0}$, define a homomorphism of polynomial rings
\begin{equation*}
    \psi_{\alpha}:\mathbb{K}[x_1, \ldots, x_n] \rightarrow \mathbb{K}[x_1, \ldots, x_n] 
    \quad\text{by}\quad
    x_i\mapsto x_i^{\alpha_i}.
\end{equation*}

First we note that $I$ is not necessarily geometrically vertex decomposable allowing substitution if there is some $\alpha \in \mathbb Z^n_{> 0}$ such that $\psi_{\alpha}^{-1}(I)$ is geometrically vertex decomposable. For instance, if $I=\langle x_1^3x_2, x_1^4,x_2^4\rangle$ and $\alpha=(2,1)$, then $\psi_\alpha^{-1}(I) = \langle x_1^2x_2,x_1^2,x_2^4 \rangle = \langle x_1^2,x_2^4\rangle$. In this case $x_1^3x_2\notin \mathrm{Im}(\psi_\alpha)$, so we restrict to the cases where $\alpha$ can be chosen such that $I\subset \mathrm{Im}(\psi_\alpha)$.

Next we note that it is not necessarily true that an ideal $I$ is $<$-compatibly geometrically vertex decomposable allowing substitution if and only if there is some $\alpha$ such that $\psi_\alpha^{-1}(\init_<(I))$ is squarefree and whose Stanley-Reisner complex is $<$-compatibly vertex decomposable, such as the $N$ ideal from part (b) of Example \ref{ex: degenerate cases}. 
Indeed, if $I=\langle x_1^2x_2,x_2^2x_3^2,x_1x_3^2\rangle$, then there is no $\alpha$ for which $I\subset\mathrm{Im}(\psi_\alpha)$ and $\psi_\alpha^{-1}(I)$ is geometrically vertex decomposable. However, $I$ is geometrically vertex decomposable allowing substitution, and $\psi^{-1}_{(2,1)}(N_{x_3,I})$ and $\psi^{-1}_{(1,2)}(C_{x_3,I})$ are squarefree. The main issue that arises is that there need not be a substitution map that is compatible with every step of the decomposition process.

Finally, another potential issue in relating the decomposability of two ideals via $\psi_\alpha$ is that the extension of a primary decomposition of $J$ with respect to $\psi_\alpha$ need not be a primary decomposition for $\psi_\alpha(J)R$. Indeed, if we write $\psi_{\alpha}:A\rightarrow B$, then the associated primes satisfy

\[ \mathrm{Ass}_B(B/JB) = \bigcup_{p\in \mathrm{Ass}_{A}(A/J)}\mathrm{Ass}(B/pB),\]
so the extension of each $p\in \mathrm{Ass}_{A}(A/J)$ might produce new associated primes (but by the proof of the next theorem, these new primary components are all minimal with the same height in our situation). For instance, if $J=\langle x-y\rangle$, and $\alpha = (2,2)$, then $\psi_\alpha(I)R = \langle x^2-y^2\rangle = \langle x-y\rangle\cap\langle x+y\rangle$. In the above context, $J=\langle x^2-y^2\rangle \subset \mathbb{K}[x^2,y^2]$ and $I\subset R$ have exactly one primary component, but after extending $J$ to $R$ we get that the associated primes of $JR$ all lie above the one primary component. In fact $\langle x-y\rangle\cap \mathbb{K}[x^2,y^2] = \langle x+y\rangle\cap \mathbb{K}[x^2,y^2]= J.$

We now give the relation between geometrically vertex decomposability allowing substitution and vertex decomposability.

\begin{theorem}\label{thm: extension GVD}
    Let $R=\mathbb{K}[x_1,\ldots,x_n]$ and $\psi_\alpha$ be defined as above. If $I\subset R$ is geometrically vertex decomposable allowing substitution, then so is the extension $\psi_\alpha(I)R$.
\end{theorem}
\begin{proof}
 If $\{g_1,\ldots,g_k\}$ is a Gr\"obner basis with respect to a $y$-compatible order for $I\subset R$, then $\{\psi_\alpha(g_1),\ldots, \psi_\alpha(g_k)\}$ is a Gr\"obner basis for $J=\psi_\alpha(I)R$ for the same order. Then $C_{y,J} = \psi_\alpha(C_{y,I})R$ and $N_{y,J} = \psi_\alpha(N_{y,I})R$, and if $\init_y(I) = C_{y,I}\cap(N_{y,I}+\langle y^d\rangle)$, then $\init_y(J) = C_{y,J}\cap(N_{y,J}+\langle y^{d\alpha_y}\rangle)$, where $\alpha_y$ is the entry of $\alpha$ corresponding to $y$. 

Similarly, the extension $\psi_\alpha(I)R$ is unmixed if $I$ is. On one hand, $\psi_\alpha$ defines an isomorphism between $R=\mathbb{K}[x_1,\ldots,x_n]$ and $S=\mathbb{K}[x_1^{\alpha_1},\ldots,x_n^{\alpha_{n}}]$, so a primary decomposition of $I$ in $R$ yields a primary decomposition of $\psi_\alpha(I)S$ in $S$ after applying $\psi_\alpha$. On the other hand, $\psi_\alpha$ defines a finite flat extension of its image $S$ to $R$.

Flatness guarantees that the associated primes of the extension $\psi_\alpha(I)R$ are determined by those of $\psi_\alpha(I)S$, which are in turn determined by those of $I$ by the above (for example, by \cite[Corollary 9.1]{Matsumura}). By the going-up property for finite ring extensions and going-down property for flat extensions, the height of a prime ideal is preserved under the extension, and since the height of a primary ideal is the same as its radical (which is prime), we have that the height is preserved for the extension of the primary components of $I$. Furthermore, flatness preserves the minimality of primes, so an associated prime being minimal for $I$ implies minimality for its extension, proving unmixedness. 

The result follows by applying these results to every ideal $N_{-,-}$ and $C_{-,-}$ that appears in a geometric vertex decomposition allowing substitution of $I$. Degenerate cases are handled similarly (in particular, if $N=C$, then $\psi_\alpha(N)R=\psi_\alpha(C)R$). 
\end{proof}

\begin{corollary} \label{lex-GVDsub and lex-vertex decomposable}
Let $<$ be a lexicographic order on $R$. An ideal $I \subseteq R$ is $<$-compatibly geometrically vertex decomposable allowing substitution if there is some $\psi_\alpha$ such that $I\subset \mathrm{Im}(\psi_\alpha)$ and $\psi_{\alpha}^{-1}(\init_<(I))$ is the Stanley--Reisner ideal of a $<$-compatibly vertex decomposable simplicial complex.
\end{corollary}

\begin{proof}
By the assumptions, $\init_<(\psi_\alpha^{-1}(I)) = \psi_\alpha^{-1}(\init_<(I))$. Therefore, by \cite[Proposition 2.14]{KR}, $\psi_{\alpha}^{-1}(\init_<(I))$ is the Stanley--Reisner ideal of a $<$-compatibly vertex decomposable simplicial complex if and only if $\psi_\alpha^{-1}(I)$ is $<$-compatibly geometrically vertex decomposable. Since $I\subset \mathrm{Im}(\psi_\alpha)$, we have that $I = \psi_\alpha(\psi_\alpha^{-1}(I))R$. The result follows by Theorem \ref{thm: extension GVD}.
\end{proof}

\section{Liaison theory}
\label{GVD <-> liaison}

\subsection{Background on liaison theory}
We first provide the necessary background on liaison theory.
We follow \cite[Section 3]{KR}, so our treatment here will be brief.
For the history of liaison and a more in-depth review, see one of \cite{KMMRNP,MNnotes}.
For the relation between liaison and Gr\"obner theory, we refer the reader to \cite{GMN}.

We work with the coordinate ring $R = \mathbb K[x_0, x_1, \ldots, x_n]$ of $\mathbb P^n$ equipped with the standard grading, where $\mathbb K$ is an arbitrary field.
Fix ideals $I$, $C$, and $N$ of $R$ that are homogeneous, saturated, and unmixed, that define subschemes, $V_I$, $V_C$, and $V_N$ of $\mathbb P^n$, respectively.
The notation here should remind the reader of the ideals defined in \Cref{GVD substitution}; in \Cref{elementary biliaison}, the roles of $C$ and $N$ in will be played by ideals $C_{y, I}$ and $N_{y, I}$ as in \Cref{one step gvd}.

\begin{definition} \label{direct $G$-link}
    As above, let $I$, $C$, $N$ be homogeneous, saturated, and unmixed ideals of $R$.
	Suppose that $V_N$ is arithmetically Gorenstein.
	We say that $V_I$ and $V_C$ are {\bf directly algebraically $G$-linked} by $V_N$ if $N \subseteq I \cap C$ and if $N:I = C$ and $N:C = I$.
\end{definition}

As with the cases of vertex decomposition \cite{NR} and geometric vertex decomposition \cite{KR}, the remainder of the present manuscript will concern itself with \emph{elementary $G$-biliaisons} between $I$ and $C$, which implies that $V_I$ and $V_C$ are $G$-linked in two steps (see \Cref{elementary biliaisons are links}).
Moreover, in \Cref{GVD and liaison}, we will see that these elementary $G$-biliaisons arise as nondegenerate geometric vertex decompositions allowing substitution, and each such decomposition gives rise to an elementary $G$-biliaison.

Recall that a ring is {\bf G$\mathbf{_0}$} if the localization at any prime ideal of height $0$ is Gorenstein.

\begin{definition} \label{elementary biliaison}
	We continue in the notation of \Cref{direct $G$-link}.
    Suppose that $\height(I) = \height(C)$.
    Let $d \in \mathbb Z$.
	The ideal $I$ is obtained from $C$ by an {\bf elementary $G$-biliaison of height $d$} if there exists a G$_0$ ideal $N \subseteq I \cap C$ of $R$ such that $\height(N) = \height(I)-1$ and which admits an isomorphism of graded $R/N$-modules $I/N \cong [C/N](-d)$.
\end{definition}

\begin{theorem}[{\cite[Theorem 3.5]{Hartshorne}}] \label{elementary biliaisons are links}
	In the notation of \Cref{elementary biliaison}, if $I$ is obtained from $C$ by an elementary $G$-biliaison (of any height), then $V_I$ is $G$-linked to $V_C$ in two steps.
\end{theorem}

The $G$-links in \Cref{direct $G$-link} give rise to an equivalence relation on subschemes of $\mathbb P^n$ by identifying any subschemes between which there exists a finite sequence of links.

\begin{definition} \label{$G$-linked}
	Let $V_1, \ldots, V_k$ be subschemes in $\mathbb P^n$.
	We say that $V_1$ and $V_k$ are in the same {\bf Gorenstein liaison class} (abbreviated {\bf $G$-liaison class}) if there exist $G$-links $V_i \sim V_{i+1}$ for all $i = 1, \ldots, k-1$.
	In this case, we say that $V_1$ and $V_k$ are $G$-linked in $k-1$ steps.
\end{definition}

In the notation of \Cref{$G$-linked}, when $V_k$ is a complete intersection, we abbreviate ``$V_1$ is in the Gorenstein liaison class of a complete intersection'' to ``$V_1$ is {\bf glicci}''.
An unmixed ideal $I$ of $R$ is {\bf glicci} if it defines a glicci subscheme of $\mathbb P^n$.
In particular, this requires that $I$ is homogeneous and saturated.
This special case of $G$-liaison classes of complete intersections is of particular importance in liaison theory, in part due to the following open problem.

\begin{question}[{\cite[Question 1.6]{KMMRNP}}] \label{CM => glicci?}
	Is every arithmetically Cohen--Macaulay subscheme glicci?
\end{question}

We refer the reader to \cite[Section 3.2]{KR} for a discussion on the history of \Cref{CM => glicci?}.
However we note here that many results in the direction of this question arise from combinatorial contexts, such as ladder Pfaffian schemes \cite{DNG} and determinantal schemes \cite{Gorla}.

\subsection{Connections between liaison and geometric vertex decomposition} \label{GVD and liaison}

In this subsection, we set $R = \mathbb K[\mathbf x]$, where $\mathbb K$ is any field and $\mathbf x$ is a finite set of indeterminates.
Our first result in this subsection is a generalization of \cite[Theorem 6.1]{KR}, but follows its proof very closely with some minor changes.

\begin{theorem}
Let $I$, $C$ and $N\subseteq I\cap C$ be ideals of $R$, and let $<$ be a $y$-compatible term order. Suppose that the reduced Gr\"obner basis of $I$  with respect to $<$ has the form $\left\{ y^{d_i}q_i + r_i \right\}$ such that $d_i$ is either $0$ for some fixed integer $d > 0$ and \eqref{usual gvd conditions} is satisfied. Suppose also that no term of any element of the reduced Gr\"obner basis of $N$ is divisible by $y$. If there exists an isomorphism $\varphi: C/N \xrightarrow{f/g} I/N$ of $R/N$-modules for some $ f, g \in R$ not zero-divisors on $R/N$ with $\text{in}_y(f)/g = y^d$, then $\init_y(I) = C \cap ( N+\langle y^d \rangle )$ is a geometric vertex decomposition allowing substitution of $I$.  
\end{theorem}

\begin{proof}
By assumption, the reduced Gr\"obner basis of $I$ is $\{y^dq_1+r_1, \ldots, y^dq_k+r_k, h_1, \ldots, h_\ell\}$ where $y$ does not divide any term of $q_i$ for $1 \leq i \leq k$ nor any term of $h_j$ for $1 \leq j \leq \ell$, and $y^d$ does not divide any term of any $r_i$ for $1 \leq i \leq k$. Hence, $\init_y(I) = \langle y^dq_1, \ldots, y^dq_k, h_1, \ldots, h_\ell \rangle$, and this generating set is a Gr\"obner basis of $\init_y(I)$ with respect to $<$.

We claim first that $N = \langle h_1, \ldots, h_\ell \rangle$.  Because no term of any element of the reduced Gr\"obner basis of $N \subseteq I$ is divisible by $y$, each such element must be a polynomial in the $h_i$ for $1 \leq i \leq \ell$, and so $N \subseteq \langle h_1, \ldots, h_\ell \rangle$, from which it follows that $\text{in}_y(N) = N$ and that $y^d$ is not a zero-divisor on $R/N$.  For the other inclusion, suppose there is an $h_i \in I \setminus N$ for some $1 \leq i \leq \ell$.  Then there exists some $c \in C \setminus N$ and $n \in N$ such that $c f = gh_i+n$, where $c$ has been chosen to have the smallest possible $e$ for which $y^e$ divides $\init_y(c)$. Taking initial $y$-forms yields
\[
\init_y(c)y^dg = \init_y(c)\cdot \init_y(f)  =\init_y(c f)  = \init_y(gh_i+n).
\]
Note that $\init_y(g) = g$ by the assumption that $g$ divides $\init_y(f)$. If $g \in \langle y^m \rangle \setminus \langle y^{m+1} \rangle$, then $gh_i \in \langle y^m \rangle \setminus \langle y^{m+1} \rangle$ while $\init_y(c)y^dg  \in \langle y^{m+d} \rangle$. Thus, we see that $\init_y(c)y^dg = \init_y(n)$. Hence, $\init_y(c)y^dg\in N$ (as $\init_y(N) = N$) and so $\init_y(c)\in N$ (as $N:\langle y^dg\rangle = N$).

Set $c' = c-\init_y(c) \in C \setminus N$, which has an initial $y$-form not divisible by $y^e$.  But $\varphi(c'+N) = \varphi(c+N) = h_i+N$, contradicting the minimality of $e$.  Hence, $N = \langle h_1, \ldots, h_\ell \rangle$. 

Next, we will show that $C = \langle q_1, \ldots, q_k, h_1, \ldots, h_\ell \rangle$.  By assumption, $N \subseteq C$, and so it suffices to show that the $q_i$ for $1 \leq i \leq k$ generate $C$ over $N$.  In order to establish this, we will show that $\psi: C/N \xrightarrow{\cdot y^d} \text{in}_y(I)/N$ is an isomorphism. For each $i = 1, 2, \ldots, k$, consider the class of $y^dq_i + r_i$ in $I/N$.
Let $c_i \in C\setminus N$ be a minimal representative (with respect to $y^e$ dividing $\init_y(c)$) of the class of $\varphi^{-1}(y^dq_i + r_i)$.
We will show that the image under $\psi$ of the class represented by $c_i$ is the class of $y^dq_i$.

Let $m_i$ be the least positive integer such that $\init_y(c_i) \notin \langle y^{m_i} \rangle$.
We will show that $m_i = 1$.
Assume otherwise that $m_i > 1$ for the sake of a contradiction.
Note that 
\begin{equation*}
    [(f/g)c_i] = [y^dq_i + r_i] 
    \quad\iff\quad 
    [fc_i] = [g(y^dq_i + r_i)],
\end{equation*}
where the square brackets denote classes modulo $N$.
Equivalently, there is some $n_i \in N$ such that 
\begin{equation*}
    fc_i = g(y^dq_i + r_i) + n_i
\end{equation*}
in $R$.
Then, $\init_y(g(y^dq_i + r_i)+n_i) = \init_y(fc_i)$.
Since we assumed that $\init_y(f)/g = y^d$, we obtain
\begin{equation*}
    \init_y\big(g(y^dq_i + r_i)+n_i\big) = y^d g ~ \init_y(c_i).
\end{equation*}
Pick $m$ such that $g \in \langle y^m \rangle \setminus \langle y^{m+1} \rangle$, so our assumption that $m_i > 1$ implies that this initial $y$-form is in the ideal $\langle y^{d+m+1} \rangle$.
On the other hand, since $y$ does not divide any term of $q_i$ and $y^d$ does not divide any term of $r_i$, it follows that 
\begin{equation*}
    y^d g ~ \init_y(c_i) 
    = \init_y\big(g(y^dq_i + r_i)+n_i\big)
    = \init_y(n_i) \in \init_y(N) = N,
\end{equation*}
and so $\init_y(c_i) \in N$.

Then $c_i' = c_i - \init_y(c_i) \in C\setminus N$, and $\init_y(c_i') \notin \langle y^{m_i} \rangle$.
But since $c_i'$ differs from $c_i$ only by an element of $N$, it follows that $c_i'$ also represents the class of the preimage of $y^dq_i + r_i$ under $\varphi$, which contradicts the minimality of $c_i$.
Hence $\init_y(c_i) \notin \langle y \rangle$, which implies that $\init_y(c_i) = c_i$.

From the former fact and the relationship $y^d g \cdot \text{in}_y(c_i) = \text{in}_y\left(g(y^dq_i+r_i)+n_i\right)$, we have either $y^d g c_i = gy^dq_i$ (if $\text{in}_y(g(y^dq_i+r_i)+n_i) = \text{in}_y(g(y^dq_i+r_i))$) or $y^d g c_i = gy^dq_i+gy^dn_i'$ for some nonzero $n_i' \in N$ (using $N:\langle y^dg\rangle = N$ and $\text{in}_y(N) = N$). In either case, the $\psi(c_i)$ is the class of $y^dq_i$ in $\text{in}_y(I)/N$, which is to say that $\psi$ is surjective.  Also, $\psi$ is injective because $y^d$ is not a zero-divisor on $R/N$.  Now because the $y^dq_i$ for $1 \leq i \leq k$ generate $\text{in}_y(I)$ over $N$ and $\psi$ is an isomorphism under which the preimage of the class of $y^dq_i$ is the class of $q_i$ for each $1 \leq i \leq k$, it must be that $C$ is generated over $N$ by $\{q_1, \ldots, q_k\}$ and that $C = \langle q_1, \ldots, q_k, h_1, \ldots, h_\ell \rangle$.

By \cite[Theorem 2.1(a)]{KMY}, the specified generating sets for $\text{in}_y(I)$, $N$, and $C$ are all Gr\"obner bases for them, and so it follows from \cite[Theorem 2.1(b)]{KMY} that $\text{in}_y(I) = C \cap (N+\langle y^d \rangle)$ is a geometric vertex decomposition allowing substitution of $I$.  
\end{proof}

We would now like to show that a nondegenerate geometric vertex decomposition allowing substitution $\init_y(I) = C_{y,I} \cap (N_{y, I} + \langle y^d \rangle)$ yields an $R/N$-module isomorphism that, when $I$ is homogeneous, can be used to define an elementary $G$-biliaison of height $d$. We closely follow the proof of \cite[Theorem 4.1]{KR}.  However, one significant difference between the definition of geometric vertex decomposability and that which allows substitution is that in the latter, $y$ can appear in the $r_i$ of the expression $y^{d_i}q_i+r_i$ from \eqref{usual gvd conditions}. This forces us to address this potential issue in the proof, preventing us from saying that the proof follows \emph{mutatis mutandis} from that in \cite[Theorem 4.1]{KR} after replacing $y$ with $y^d$. We also do not assume that $\mathbb{K}$ is infinite, and so make the appropriate adjustments. To give a self-contained argument, we provide a full proof below. 

\begin{theorem} \label{one-step gvds and isomorphisms of modules}
    Suppose that $I \subseteq R$ is an unmixed ideal with a nondegenerate geometric vertex decomposition allowing substitution with respect to some $y \in \mathbf x$, 
    \[ \init_y(I) = C_{y, I} \cap (N_{y, I} + \langle y^d \rangle) \]
    such that $N_{y,I}$ is also unmixed.
    Then, there is an isomorphism $I/N_{y,I} \cong C/N_{y,I}$ of $R/N_{y,I}$-modules.

    Moreover, if $I$ is homogeneous, then so are $C_{y, I}$ and $N_{y, I}$, and the isomorphism above is an isomorphism $I/N_{y,I} \cong \left[ C_{y,I}/N_{y,I} \right](-d)$ in the category of graded $R/N_{y,I}$-modules.
\end{theorem}

\begin{proof}
    We modify the argument given for \cite[Theorem 4.1]{KR} (although we do not assume that we are working over an infinite field; see the footnote on page 31 of \cite{FKRS}).
    With respect to a $y$-compatible term order $<$, write the reduced Gr\"obner basis of $I$ as 
    \[ \mathcal G = \{ y^dq_1 + r_1 , \ldots, y^dq_k + r_k, h_1, \ldots, h_\ell \}, \]
    subject to the conditions given in \eqref{usual gvd conditions} and such that $y$ does not divide any term of any $h_i$.
    Define ideals of $R$ by
    \begin{itemize}
        \item $C \coloneqq C_{y, I} = \langle q_1, \ldots, q_k, h_1, \ldots, h_\ell \rangle$,
        \item $N \coloneqq N_{y, I} = \langle h_1, \ldots, h_\ell \rangle$.
    \end{itemize}
    It is straightforward to see that $N \subseteq I \cap C$.
    We turn our attention to finding regular elements of $R/N$.
    To that end, we claim that for any minimal prime $Q$ of $N$, the following hold:
    \begin{enumerate}[(i)]
        \item \label{min prime claim 1} $\langle q_1, \ldots, q_k \rangle \not\subseteq Q$
        \item \label{min prime claim 2} $\langle y^dq_1 + r_1 , \ldots, y^dq_k + r_k \rangle \not\subseteq Q$
    \end{enumerate}
    \begin{proof}[Proof of claim]
        \renewcommand{\qedsymbol}{$\square$}
        Let $Q$ be a minimal prime of $N$.
        Since $N$ is unmixed, we have that $\height Q = \height N$.
        
        Assume towards a contradiction that $\langle q_1, \ldots, q_k \rangle \subseteq Q$.
        This, together with the assumption that $N \subseteq Q$, implies that $C \subseteq Q$.
        So we have that $\height C \le \height Q$, which contradicts \Cref{thm: GVDsub properties}\eqref{height formula}.
        This proves \eqref{min prime claim 1}. Our argument for \eqref{min prime claim 2} is similar. Assume that $\langle y^dq_1 + r_1, \ldots, y^dq_k + r_k \rangle \subseteq Q$. This implies that $I \subseteq Q$, which again leads to a contradiction of \Cref{thm: GVDsub properties}\eqref{height formula}.
    \end{proof}

    We apply prime avoidance to choose scalars $a_1, \ldots, a_k \in \mathbb K$ so that neither $u \coloneqq a_1q_1 + \cdots + a_kq_k$ nor $v \coloneqq a_1(y^dq_1 + r_1) + \cdots + a_k(y^dq_k + r_k)$ is an element of any minimal prime of $N$.
    Using the unmixedness assumption on $N$, it follows that neither $u$ nor $v$ is a zero-divisor on $R/N$.
    Define a map $\varphi:C \to I/N$ given by $f \mapsto fv/u$.
    We claim that for every $f \in C$, there exists a unique coset $\overline g \in I/N$ so that, for some $g \in R$ with $\overline g$ in the class of $g$ in $N$, we have $fv - gu \in N$.
    That is, we claim that $\varphi$ is well-defined and, additionally, we claim that $\varphi$ is surjective.

    \begin{proof}[Proof of claim]
        \renewcommand{\qedsymbol}{$\square$}
        We first show uniqueness, then existence.
        Suppose that there exist $g_1, g_2 \in I$ such that $n_1 \coloneqq fv - g_1u$ and $n_2 \coloneqq fv - g_2u$ are in $N$.
        This implies that $(g_1 - g_2)u = n_1 - n_2$, which is in $N$.
        Since we constructed $u$ to be a nonzero-divisor on $N$, we have that $g_1 - g_2$ is also in $N$.
        So there is at most one such $\overline g \in I/N$.

        For existence, fix some $f \in I$.
        If $f \in N$ also, then the choice of $\overline g = \overline 0$ works.
        Otherwise, we reduce to the case that $f = q_j$ for some $j \in \{1, \ldots, k\}$ and claim that $\overline g = \overline{y^dq_j + r_j}$ works.
        First compute, 
        \[ (y^dq_j + r_j)u - q_jv = r_j(a_1q_1 + \cdots + a_kq_k) - q_j(a_1r_1 + \cdots + a_kr_k). \]
        Denote by $w$ the right-hand side.
        Because, from the left-hand side above, both $y^dq_j + r_j$ and $v$ are in $I$, we have that $w \in I$ as well.
        Recall from our construction of $\mathcal G$ that $y^d$ does not divide any term of any $r_i$ and $y$ does not divide any term of any $q_i$.
        Hence $\init_<(w)$, where $<$ our fixed $y$-compatible order, is not divisible by the leading term of any $y^dq_i + r_i$, for any $i \in \{1, \ldots, k\}$.
        Because $\mathcal G$ is a Gr\"obner basis with respect to $<$, it follows that $w$ can be expressed as a polynomial combination of $h_1, \ldots, h_\ell$.
        Hence $w \in \langle h_1, \ldots, h_\ell \rangle = N$.

        Multiplication by $v$ thus gives a map $C \to u(I/N)$, the image of which maps, by multiplication by $1/u$, isomorphically to $I/N$.
        We conclude that $\varphi$ is a well-defined map.
        Moreover, because $I = N + \left\langle y^dq_i + r_i \mid i \in [k] \right\rangle$, we have also shown that $\varphi$ is surjective.
    \end{proof}
    It follows from our work above that $N = \ker \varphi$.
    Indeed, the forward inclusion holds because $\varphi(h_i) = \overline 0$ in $I/N$ for any $i \in [k]$, while the reverse inclusion holds as $v$ is a nonzero-divisor on $N$.
    Thus $\varphi$ induces an isomorphism $\overline\varphi: C/N \to I/N$.

    To complete the proof, we now assume that $I$ is homogeneous. This also implies that $C$ and $N$ are homogeneous (using that $I$ has a homogeneous Gr\"obner basis for instance). The map $\overline\varphi$ increases degree by $d$, so we have an isomorphism $I/N \cong [C/N](-d)$ of graded $R/N$-modules.
\end{proof}

\begin{corollary} \label{biliaison from nondegen onestep}
Let $I$ be a homogeneous, saturated, unmixed ideal of $R$ and $\init_y(I)=C_{y,I}\cap(N_{y,I}+\langle y^d \rangle)$ a nondegenerate geometric vertex decomposition allowing substitution with respect to some variable $y$ of $R$. Assume that $N_{y,I}$ is Cohen-Macaulay and $G_0$ and that $C_{y,I}$ is unmixed. Then $I$ is obtained from $C_{y,I}$ by an elementary $G$-biliason of height $d$.
\end{corollary}
\begin{proof}
The required height condition follows from \Cref{thm: GVDsub properties}\eqref{height formula} and the isomorphism follows from \Cref{one-step gvds and isomorphisms of modules}. Furthermore, $N_{y,I}$ and $C_{y,I}$ are homogeneous by Theorem \ref{one-step gvds and isomorphisms of modules}.
By \cite[Lemma 4.2]{KR}, since both $N_{y,I}$ and $C_{y,I}$ are unmixed, each ideal must be saturated or have the maximal irrelevant ideal $\mathfrak{m}$ as its radical. By definition, the radical of $N_{y,I}$ and $C_{y,I}$ in $R$ cannot be $\mathfrak{m}$ (since $y$ does not divide any term of their reduced Gr\"obner basis for instance). Therefore, each is saturated, and the result follows.
\end{proof}

\subsection{Glicci Ideals} \label{sec: glicci}

We now turn our attention to producing a sequence of elementary $G$-biliaisons that will link an ideal which is geometrically vertex decomposable allowing substitution to a complete intersection ideal. We can proceed in a similar way to the proof of \cite[Theorem 4.4]{KR}, where each intermediate ideal will be equal to an $N$ or $C$ ideal (depending on whether the decomposition is degenerate). One difference is that the elementary $G$-biliaisons may have height greater than $1$. There are other issues that arise from the fact that the ideals involved may not be radical, which requires extra care. 

The first issue is about the saturation of the ideals involved in the decomposition. In order to argue inductively later in this section, we require that the ideals either be a complete intersection, or are saturated and can be linked to a complete intersection. Among radical ideals, the homogeneous maximal ideal is the only unsaturated ideal that is geometrically vertex decomposable, and only occurs as a base case, so there is never an issue with lifting the linkage of the $C$ and $N$ ideals to linkage for $I$. For instance, if $I=\langle xy,z\rangle$, then the contraction of $C=C_{x,I}=\langle y,z\rangle$ to $R=\mathbb{K}[y,z]$ is not saturated, but it is a complete intersection. Extending this ideal back to $S=R[y]$ yields $CS = C$, which is saturated and a complete intersection. In the non-radical case however, we might have an unsaturated ideal which is not a complete intersection (for instance, $\langle x^2, xy, y^2\rangle$). We will see that this cannot occur if the ideal is also geometrically vertex decomposable allowing substitution. 

The second issue pertains to the generically Gorenstein property. By definition of an elementary $G$-biliaison, we must have an $N$ ideal which is $G_0$. In the radical case, the $N$ ideals are unmixed and radical, so the property immediately follows. In the non-radical case, we require the the full geometric vertex decomposition allowing substitution to extend the $G_0$ property from the base cases. We now proceed with two auxiliary lemmas needed to address these issues. 

\begin{lemma}\label{lem: unsaturated GVDsub}
Suppose that $I\subset R = \mathbb K[\mathbf x]$ is a homogeneous ideal that is geometrically vertex decomposable allowing substitution such that $\sqrt{I}=\mathfrak{m}$, the homogeneous maximal ideal of $R$. Then $I$ is a complete intersection. 
\end{lemma}
\begin{proof}
If $I$ is not saturated, then $\init_<(I)$ is also not saturated for any choice of monomial order $<$ on $R$, since the property of being saturated is an open condition. Therefore, it suffices to prove the result for monomial ideals.
Indeed, if $\init_<(I)$ is a complete intersection, then $I$ is too since the height is preserved under degeneration and the minimal number of generators for each is the same.

Suppose that $I$ is a monomial ideal, and proceed by induction on $n = \dim R$. 
If $n = 0$, then there is nothing to show, so take $n \ge 1$.
By assumption, there is some variable $y \in \mathbf x$ in $R$ such that $\init_y(I) = C_{y,I}\cap(N_{y,I}+\langle y^d\rangle)$. In fact, we can write the unique minimal generating set of $\init_y(I)$ as
\begin{equation*}
  \langle u_1y^d,\ldots,u_ky^d,m_1,\ldots,m_r\rangle,  
\end{equation*}
where $y$ does not divide any $u_i$ or $m_i$. On the other hand, since $\sqrt{\init_<(I)}=\mathfrak{m}$, then $y^N\in \init_<(I)$ for some $N$, which can only happen if $u_i=1$ for some $i$ and $N=d$. 
Thus our minimal generating set is of the form
\begin{equation*}
    \init_y(I)=\langle y^d, m_1,\ldots, m_r\rangle   
\end{equation*}
which means that the decomposition is degenerate. In this case, $\init_y(I)$ is a complete intersection if and only if the contraction of $N_{y,I} =\langle m_1,\ldots, m_r\rangle$ to $\mathbb K[\mathbf x \setminus y]$ is a complete intersection, and we are done by induction.
\end{proof}

\begin{lemma} \label{G_0}
    Suppose that an unmixed ideal $I \subset R$ has a geometric vertex decomposition allowing substitution $\init_y(I) = C_{y, I} \cap (N_{y, I} + \langle y^d \rangle)$.
    If both $C_{y, I}$ and $N_{y, I}$ are unmixed and $G_0$, then $I$ is also $G_0$.
\end{lemma}
\begin{proof}
Recall that an ideal $I$ is generically Gorenstein ($G_0$) if the localization $(R/I)_{\mathfrak p}$ is Gorenstein for all minimal primes $\mathfrak p$ of $I$. This is an open condition, so it suffices to show that $\init_y(I)$ is $G_0$. If the decomposition is degenerate, then the result is clear, since either $I=C_{y,I}=N_{y,I}$ or $\init_y(I) = N_{y,I}+\langle y^d\rangle$. Therefore, we assume that the decomposition is nondegenerate.

We consider irredundant primary decompositions
    \begin{equation*}
        C=C_{y, I} = P_1 \cap \cdots \cap P_m
        \quad\text{and}\quad
        N=N_{y,I} = Q_1 \cap \cdots \cap Q_n.
    \end{equation*}
    Since both $C$ and $N$ are $G_0$, we must have that $(R/C)_{\sqrt{P_i}}$ is Gorenstein for $i=1,\ldots,m$ and that $(R/N)_{\sqrt{Q_j}}$ is Gorenstein for $j=1,\ldots,n$. Since $N$ is defined by generators not involving $y$, we have that  
    \[N+\langle y^d\rangle = (Q_1+\langle y^d\rangle)\cap\ldots\cap(Q_n+\langle y^d\rangle). \]
    Furthermore, 
    \[R/(N+\langle y^d\rangle) \cong (\mathbb{K}[\mathbf{x}\setminus y]/N) \otimes_{\mathbb{K}} (\mathbb{K}[y]/\langle y^d\rangle),\]
    and the contractions of $\sqrt{Q_j+\langle y^d\rangle}$ to $\mathbb K[\mathbf x \setminus y]/N$ and $\mathbb K[y]/\langle y^d\rangle$ are $\sqrt{Q_j}$ and $\langle y\rangle$ respectively, so 
    \[R/(N+\langle y^d\rangle)_{\sqrt{Q_i+\langle y^d\rangle}} \cong (\mathbb{K}[\mathbf{x}\setminus y]/N)_{\sqrt{Q_j}} \otimes_{\mathbb{K}} (\mathbb{K}[y]/\langle y^d\rangle)_{\langle y\rangle}\]
    which are each clearly Gorenstein, and hence their tensor product (as finitely generated $\mathbb{K}$-algebras) is Gorenstein too. 

    Since $I$ is unmixed, $\init_y(I)$ is equidimensional (by the proof of Lemma 2.8 in \cite{KR} for instance). We obtain a primary decomposition for $\init_y(I)$,
    \begin{align*}
        \init_y(I)
        &= (P_1 \cap \cdots \cap P_n) \cap 
            \left[ (Q_1 + \langle y^d \rangle) \cap \cdots \cap (Q_m + \langle y^d \rangle )\right],
    \end{align*}
    which we will see has no embedded components. By the nondegeneracy assumptions and \Cref{thm: GVDsub properties}\eqref{height formula}, it also follows that each $P_i$ and each $Q_j + \langle y^d \rangle$ are of the same height.

    By the proof of Lemma 2.8 in \cite{KR}, since the geometric vertex decomposition is nondegenerate, no minimal prime of $N+\langle y^d\rangle$ contains a minimal prime of $C$. Similarly, the definition of $C$ and $C \neq \langle 1 \rangle$ imply that $y\notin C$, hence no minimal prime of $C$ contains a minimal prime of $N+\langle y^d\rangle$. Therefore, when we localize $\init_y(I)$ at $\sqrt{P_i}$ or $\sqrt{Q_j+\langle y^d\rangle}$, we are left with only primary components contained in the minimal prime. By the remarks above, this means that $C$ localized at $\sqrt{Q_j+\langle y^d\rangle}$ and $N+\langle y^d\rangle$ localized at $\sqrt{P_i}$ is the unit ideal. Therefore, if $\mathfrak p$ is the radical of one of these primary ideals, then 
    \[(R/\init_y(I))_{\mathfrak{p}} = (R/(C\cap(N+\langle y^d\rangle))_{\mathfrak{p}} = R_{\mathfrak{p}}/(C_{\mathfrak{p}}\cap(N+\langle y^d\rangle)_{\mathfrak{p}}) = R_{\mathfrak{p}}/C_{\mathfrak{p}} \text{ or } R_{\mathfrak{p}}/(N+\langle y^d\rangle)_{\mathfrak{p}}, \]
    and each of these is Gorenstein by assumption, proving the result. 
\end{proof}

In the argument that follows, we will make use of certain facts from liaison theory, adjusting the statement regarding the heights from \cite[Section 4.2]{KR}.  Let $T = R[y]$ for a new variable $y$:

\begin{itemize}
    \item If $I$ is obtained from $C$ via an elementary $G$-biliaison of height $d$ in $R$, then $IT$ is obtained from $CT$ via an elementary $G$-biliaison of height $d$ in $T$.
    \item If $I$ is obtained from $C$ via an elementary $G$-biliaison of height $d$ in $R$, then $IT+\langle f\rangle$ is obtained from $CT +\langle f\rangle$ via an elementary $G$-biliaison of height $d$ in $T$ if $f\in T$ is a homogeneous nonzero divisor of $T/CT$.
\end{itemize}

We use these facts to prove the following, main result of this section.

\begin{theorem} \label{GLinked to CI}
    If $I=I_0\subset R$ is a proper saturated ideal that is homogeneous and geometrically vertex decomposable allowing substitution, then there is a finite sequence of homogeneous, saturated, unmixed ideals  $I_1,\ldots, I_t$ such that $I_{j-1}$ is obtained from $I_j$ by an elementary $G$-biliaison of height $d_j$ for each $1\leq j \leq t$, and $I_t$ is a complete intersection.
\end{theorem}

\begin{proof}
Proceed by induction on $n=\dim(R)$; the $n=0$ case is clear. For the case $n\geq 1$, assume that the result holds for all ideals $I$ that are proper, homogeneous, saturated, and geometrically vertex decomposable allowing substitution, in polynomial rings whose dimension is $<n$ (so in particular, all such ideals are glicci, and hence Cohen-Macaulay). If $I$ is a complete intersection, then there is nothing to show. Otherwise, there is a variable $y \in \mathbf x$ of $R$ such that
\begin{equation*}
    \init_y(I) = C_{y,I}\cap(N_{y,I}+\langle y^{d_0}\rangle),
\end{equation*}
and the contractions of $N_{y,I}$ and $C_{y,I}$ to $S=\mathbb{K}[\mathbf x \setminus y]$ are both geometrically vertex decomposable allowing substitution. 

If the decomposition is degenerate, then we proceed as in \cite[Theorem 4.4]{KR}, with one important note. 
Suppose that we are in the degenerate case where $\sqrt{C_{y, I}} = \sqrt{N_{y, I}}$.
If $I$ is radical, then by \cite[Proposition 2.4]{KR}, we have $I = C_{y,I} = N_{y,I}$, regardless of whether or not $R/C_{y, I}$ and $R/N_{y, I}$ are Cohen-Macaulay. 
(The proof of this proposition holds for geometric vertex decompositions allowing substitution.) If $I$ is not radical, since we imposed in \Cref{recursive GVD sub} that $\init_y(I)$ is unmixed, 
\Cref{degenerate unmixedness} then implies that $I=C_{y,I}=N_{y,I}$, and so linkage for $C_{y,I}$ lifts to linkage for $I$. 
Thus, if the contraction of $C_{y,I}$ to $S$ is obtained from $I_1$ by an elementary $G$-biliaison of height $d_1$, then $C_{y,I}R= I$ is obtained from $I_1R$ in $R$. 
On the other hand, if the contraction of $C_{y,I}$ to $S$ is not saturated, then by \Cref{lem: unsaturated GVDsub}, we have that $\sqrt{C_{y,I}}=\mathfrak{m}$ and $C_{y, I}$ is a complete intersection.
Therefore, its extension to $R$ is a saturated completed intersection ideal, as required.

If $C_{y,I}=\langle 1\rangle$, then by Proposition \ref{gvd with sub <-> GB form}, we can write a reduced Gr\"obner basis for $I$ as
    \[ 
        \mathcal G = \left\{ y^{d_0} + r_1, \ldots, y^{d_0} + r_\ell , h_1, \ldots, h_m \right\} 
    \] 
satisfying \eqref{usual gvd conditions} and such that $y$ does not divide any term of $h_i$ for each $i$. Since the Gr\"obner basis is reduced, we have $\ell=1$. So we may write
\begin{equation*}
    I = N_{y,I}+\langle y^{d_0} + r\rangle
\end{equation*}
and $y^{d_0} + r$ is a homogeneous nonzero divisor of $R/N_{y,I}$, where $R/N_{y,I}$ is Cohen-Macaulay by the inductive hypothesis, and $G_0$ by Lemma \ref{G_0} (indeed $S/N_{y,I}$ is Cohen-Macaulay and $G_0$, so $R/N_{y,I}R$ is too). Then $I$ is glicci by \cite[Lemma 2.1]{MNglicci}.

Finally, for the nondegenerate case, we proceed as in the proof of \cite[Theorem 4.4]{KR}. 
Recall that we write $S = \mathbb K[\mathbf x \setminus y]$.
In this case, the inductive hypothesis for $C_{y,I}\cap S$ guarantees a finite sequence of homogeneous, saturated, unmixed ideals with the terminal ideal being a complete intersection. 
Their extensions to $R$ results in a similar sequence linking $I_1=C_{y,I}$ to a complete intersection, and \Cref{biliaison from nondegen onestep} links $I$ to $I_1$. 
Unlike the proof of \cite[Theorem 4.4]{KR}, the assumptions of \Cref{biliaison from nondegen onestep} do not follow from $N_{y,I}$ or $C_{y,I}$ being radical. 
Instead, we need that $C_{y,I}\cap S$ and $N_{y,I}\cap S$ are geometrically vertex decomposable allowing substitution (and so are unmixed) and $G_0$ by Lemma \ref{G_0}. 
Therefore, the glicci property, and hence the Cohen-Macaulay property, follows by induction.
\end{proof}

\begin{theorem}\label{cor: GVDsub => CM}
Let $I\subset R=\mathbb{K}[\mathbf x]$ be a homogeneous ideal. If $I$ is (weakly) geometrically vertex decomposable allowing substitution, then $I$ is glicci and $R/I$ is Cohen--Macaulay.
\end{theorem}

\begin{proof}
    \Cref{GLinked to CI} shows that $I$ is glicci when it is geometrically vertex decomposable allowing substitution.
    A similar argument shows the same when $I$ is weakly geometrically vertex decomposable allowing substitution.
    It suffices to show that both cases in \Cref{def: weak GVDsub} give rise to elementary $G$-biliaisons; the degenerate case is the same as for ideals that are geometrically vertex decomposable allowing substitution.
    The nondegenerate case is inductively handled by \Cref{biliaison from nondegen onestep} and \Cref{G_0}.
\end{proof}

\begin{qexample} \label{eg compare with polarization}
In this example, we will provide an alternate (yet similar) construction to show that the ideal in \cite[Example 5.18]{FKRS} is glicci. The ideal $I\subset\mathbb{K}[a,b,c,d,y]$ is generated by $\mathcal{G} =\{y^2a+yd^2,y^2c+b^3,cd^2,b^3d^2,ab^3\}$, and these generators are a Gr\"obner basis with respect to the lexicographic order $y > a > b > c > d$. We can check, for instance by using the GeometricDecomposability package \cite{CVT} in  \emph{Macaulay2} \cite{M2}, that $I$ is not geometrically vertex decomposable with respect to any monomial order. It is however geometrically vertex decomposable allowing substitution using the above order. Indeed, we have a geometric vertex decomposition allowing substitution of $I$ with respect to $y$.
Then,
\[N_{y,I} = \langle cd^2,b^3d^2,ab^3 \rangle \]
is geometrically vertex decomposable allowing substitution, using the lex-compatible order $d>b>a>c$, and 
\[C_{y,I} = \langle a, c, b^3d^2 \rangle\]
is geometrically vertex decomposable allowing substitution (with respect to any order). Therefore, by \Cref{cor: GVDsub => CM}, $I$ is glicci. 

Note that the approach in \cite{FKRS} involving polarizations yields a different result. Indeed, with polarization, regular geometric vertex decomposition can be used to establish the $G$-biliaisons, but only one squarefree variable at a time, leading to intermediate steps that do not need to be considered when allowing substitution.  For instance, the ideal $J=\langle ya + d^2,yc, cd^2,b^3d^2,ab^3 \rangle$ appears as an immediate step. Indeed, choosing $y$ at both intermediate steps in \cite[Example 5.18]{FKRS} yields the same  $C_{y,I}$ as above, yielding two elementary $G$-biliaisons of height 1, versus the one elementary $G$-biliaison of height 2 from decomposability allowing substitution.

However, as noted in the same example, the variable $a$ can be used during the intermediate step involving $J$, showing that the maps being used to $G$-link to a complete intersection can be different from those produced through geometric vertex decomposability. Polarization offers greater flexibility in terms of which variables can be used for the linkage. On the other hand, geometric vertex decomposability allowing substitution eliminates any intermediate steps needed in a polarization and yields additional Gr\"obner-geometric properties.
\end{qexample}

\section{Cohen--Macaulay toric ideals of graphs}\label{sec: CM Toric Ideals}

In this section, we will explore the application of the new techniques from earlier sections in the context of toric ideals of graphs (including weighted oriented graphs). 
We will also revisit, from our prior work with Rajchgot and Van Tuyl \cite{CDSRVT}, squarefree degeneration and its relationship with geometric vertex decomposability. 
It is an open problem to give a (combinatorial) classification of graphs whose toric ideals are Cohen--Macaulay (for results in this direction, see \cite[Proposition 10.3.1]{Villarreal} and \cite[Theorem 5.1]{HKO}).
We view this as one motivation for using the theory of geometric vertex decompositions allowing substitution in this setting.

We begin with a brief review of toric ideals of graphs.
Although toric ideals of graphs can be defined over an arbitrary field, we assume throughout this section that $\mathbb K$ is an algebraically closed field, as required for some of the results on which we rely, e.g., in the proof of \Cref{thm: tensorproduct} we use \cite[Corollary 2.8]{HNTT}.

\subsection{Toric ideals of graphs} \label{toric ideals of graphs}

A (finite simple) graph $G = (V(G), E(G))$ consists of the data $V(G) = \{x_1, \ldots, x_n\}$ of vertices and $E(G) = \{e_1, \ldots, e_q\}$ of edges, where each edge is of the form $e_i = \{ x_j, x_k \}$ with $j \neq k$.
Given a graph $G$, construct polynomial rings $\mathbb K[E(G)] = \mathbb K[e_1, \ldots, e_q]$ and $\mathbb K[V(G)] = \mathbb K[x_1, \ldots, x_n]$ where each $e_i$ and $x_j$ is treated as an indeterminate.
Define a $\mathbb K$-algebra homomorphism $\varphi_G:\mathbb K[E(G)] \to \mathbb K[V(G)]$ by $\{ x_j, x_k \} \mapsto x_jx_k$.
The \textbf{toric ideal of $G$} is defined to be the kernel of $\varphi_G$, and we denote this ideal by $I_G \coloneqq \ker \varphi_G$.

An explicit combinatorial description of the generators of $I_G$ is obtained as follows.
A \textbf{walk} of $G$ of \textbf{length} $\ell$ is an alternating sequence of vertices and edges $v_{i_0}, e_{i_1}, v_{i_1}, e_{i_2}, \ldots, e_{i_\ell}, v_{i_\ell}$ such that $e_{i_j} = \{ v_{i_{j-1}}, v_{i_j} \}$ for all $j$.
If $v_{i_0} = v_{i_\ell}$, then the walk is \textbf{closed}.
When the vertices are clear, we omit them and write $e_{i_1}, e_{i_2}, \ldots, e_{i_\ell}$.
Notice that closed walks of even length give rise to elements of $I_G$ in the following way.
For the closed even walk $v_{i_0}, e_{i_1}, v_{i_1}, e_{i_2}, \ldots, e_{i_{2\ell}}, v_{i_{2\ell}}$, we have that $v_{i_0} = v_{i_{2\ell}}$ and 
\begin{align*}
    \varphi_G \left( e_{i_1}e_{i_3} \cdots e_{i_{2\ell-1}} \right)
    = \varphi_G \left( e_{i_2}e_{i_4} \cdots e_{i_{2\ell}} \right)
    = x_{i_1}x_{i_2} \cdots x_{i_{2\ell}},
\end{align*}
and hence,
\begin{equation*}
    \varphi_G \left( e_{i_1}e_{i_3} \cdots e_{i_{2\ell-1}} - e_{i_2}e_{i_4} \cdots e_{i_{2\ell}} \right)
    = 0.
\end{equation*}

In fact, closed even walks generate $I_G$.

\begin{theorem}[{\cite[Theorem 10.1.5]{Villarreal}}]
    The toric ideal $I_G$ of a finite simple graph $G$ is generated by binomials corresponding to its closed even walks.
    That is,
    \begin{equation*}
        I_G = \left\langle e_{i_1}e_{i_3} \cdots e_{i_{2i-1}} - e_{i_2}e_{i_4} \cdots e_{i_{2\ell}} ~\middle|~ e_{i_1}, e_{i_2}, \ldots, e_{i_{2\ell}} \text{ is a closed even walk of $G$} \right\rangle.
    \end{equation*}
\end{theorem}

Moreover, certain closed even walks give rise to a universal Gr\"obner basis of the toric ideal $I_G$.
For an exponent vector $\alpha = (\alpha_1, \ldots, \alpha_n)$, we write $e^\alpha = e_1^{\alpha_1} e_2^{\alpha_2} \cdots e_n^{\alpha_n}$.
A binomial $e^\alpha - e^\beta \in I_G$ is \textbf{primitive} if there is no other binomial $e^\delta - e^\gamma \in I_G$ such that $e^\delta \mid e^\alpha$ and $e^\gamma \mid e^\beta$. We denote the set of primitive closed even walks of $I_G$ by $\mathcal{U}(I_G)$.

\begin{theorem}[{\cite[Lemma 3.2]{OhsugiHibi} and \cite[Proposition 10.1.10]{Villarreal}}] \label{primitive gens form}
    Let $G$ be a finite simple graph with toric ideal $I_G$.
    A universal Gr\"obner basis for $I_G$ consists of primitive binomials of $I_G$ that correspond to closed even walks.
    Moreover, such primitive binomials correspond to closed even walks of $G$ that have one of the following forms:
    \begin{enumerate}[(i)]
        \item an even cycle,
        \item the concatenation of two odd cycles $(C_1, C_2)$ that have exactly one common vertex, or,
        \item \label{nonsquarefree PCEwalk}
        $(C_1, W_1, C_2, W_2)$ where $C_1$ and $C_2$ are odd cycles on disjoint sets of vertices, and where $W_1$ and $W_2$ are walks in $G$ both of which have exactly one vertex in each of $C_1$ and $C_2$.
    \end{enumerate}
\end{theorem}

All of the extended definitions of geometric vertex decomposability presented in Section \ref{GVD substitution} provide a wider range of tools for classifying Cohen--Macaulay toric ideals of graphs. Indeed, in a later subsection, we will describe an infinite family of graphs that are geometrically vertex decomposable allowing substitution but not  geometrically vertex decomposable (without substitution), providing a list of ideals which are Cohen--Macaulay which couldn't be verified using the geometric vertex decomposability property alone. 

It is natural to ask whether all Cohen--Macaulay toric ideals of graphs are geometrically vertex decomposable in some sense? That is, can we classify Cohen--Macaulay toric ideals of graphs using one of the versions of geometric vertex decomposability? In the case of toric ideals of graphs with a squarefree degeneration, the conjecture is yes (see Section \ref{sec: squarefree}). In general however, as the next example demonstrates, the answer is no---or at least, not with the current set of geometric vertex decomposability tools.

\begin{qexample}\label{ex: CM not GVD}
    \begin{figure}
        \centering
        \begin{tikzpicture}[thick, main/.style={draw, circle}, scale=2, every node/.style={scale=1}]
            \node[main] (1) at (-2.25, 0) {};
            \node[main] (2) at (-1.25, -0.75) {};
            \node[main] (3) at (-1.25, 0.75) {};
            \node[main] (4) at (0, 0.75) {};
            \node[main,scale=0.75] (5) at (0, 0) {$x$};
            \node[main] (6) at (0, -0.75) {};
            \node[main] (7) at (1.25, 0.75) {};
            \node[main] (8) at (1.25, -0.75) {};
            \node[main] (9) at (2.25, 0) {};
            \draw (1) -- (2) node [midway, below left, scale=1.25] {$e_1$};
            \draw (2) -- (3) node [midway, right, scale=1.25] {$e_2$};
            \draw (1) -- (3) node [midway, above left, scale=1.25] {$e_3$}; 
            \draw (3) -- (4) node [midway, above, scale=1.25] {$e_4$};
            \draw (4) -- (7) node [midway, above, scale=1.25] {$e_5$};
            \draw (4) -- (5) node [midway, left, scale=1.25] {$e_6$};
            \draw (5) -- (6) node [midway, left, scale=1.25] {$e_7$};
            \draw (2) -- (6) node [midway, below, scale=1.25] {$e_8$};
            \draw (6) -- (8) node [midway, below, scale=1.25] {$e_9$};
            \draw (7) -- (8) node [midway, left, scale=1.25] {$e_{10}$};
            \draw (8) -- (9) node [midway, below right, scale=1.25] {$e_{11}$};
            \draw (7) -- (9) node [midway, above right, scale=1.25] {$e_{12}$};   
            \end{tikzpicture}
        \caption{The graph $G$ from \cite[Example 5.4]{HKO}.}
        \label{HKO graph}
    \end{figure}
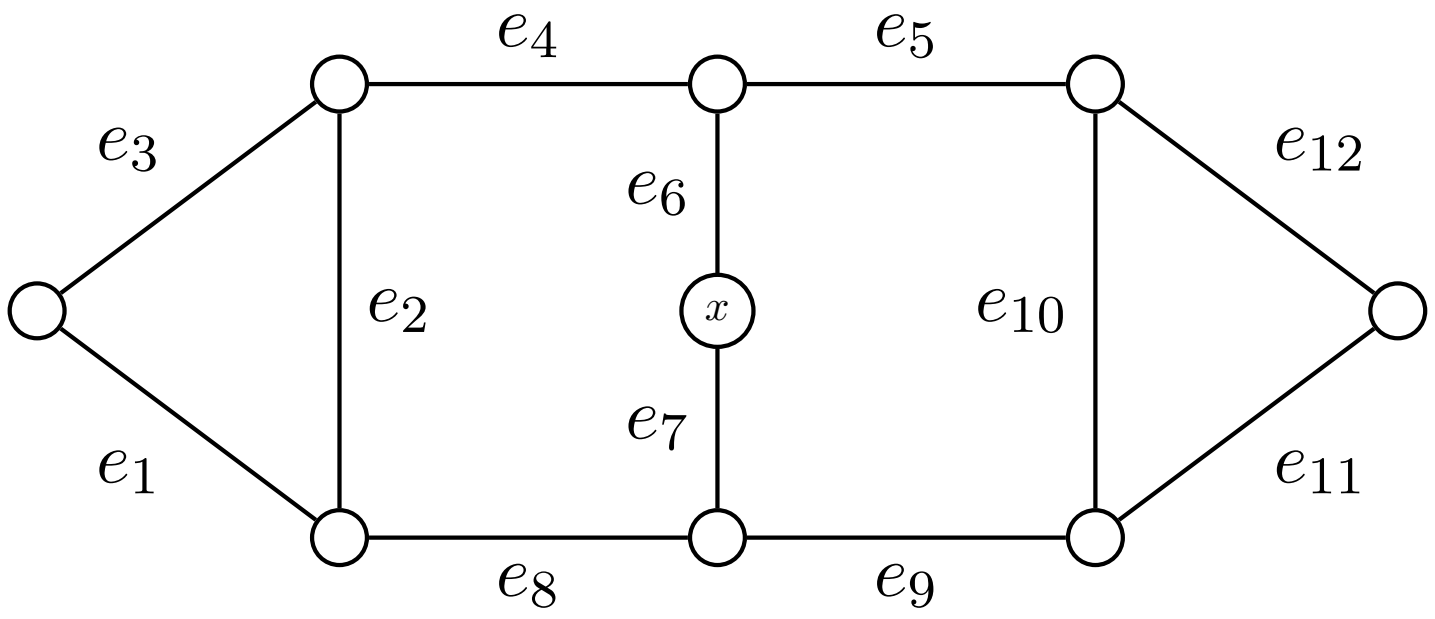
    The graph $G$ in \Cref{HKO graph} is from \cite[Example 5.4]{HKO}, and its toric ideal, given below, is Cohen--Macaulay. 
    \begin{equation*}
        I_G = \left\langle
            \renewcommand*{\arraystretch}{1.3}
            \begin{array}{lll}  
            e_5e_7e_{11}-e_6e_9e_{12}, & e_2e_5e_9-e_4e_8e_{10}, & e_1e_4e_7-e_3e_6e_8, \\ 
            e_3e_5e_8e_{11}-e_1e_4e_9e_{12}, & e_3e_8^2e_{10}e_{11}-e_1e_2e_9^2e_{12}, & e_2e_3e_5^2e_{11}-e_1e_4^2e_{10}e_{12}  
            \end{array}
        \right\rangle.
    \end{equation*}

    Although $I_G$ is Cohen--Macaulay, the toric ideal of the subgraph $H = G \setminus x$ is not Cohen--Macaulay.
    This shows that the Cohen--Macaulay property for toric ideals of graphs is not a subgraph-closed property, as noted in \cite{HKO}. 
    We also note that, from a \emph{Macaulay2} check, $I_G$ does not possess any lexicographic squarefree initial ideal. 
    Toric ideals of graphs which have a squarefree degeneration are Cohen--Macaulay, so this is an example which shows that the reverse implication does not hold.
    Another \emph{Macaulay2} computation shows that it is moreover not weakly geometrically vertex decomposable allowing substitution.
\end{qexample}

In light of \Cref{CM => glicci?}, one might be slightly alarmed by this example, especially since a direct method for demonstrating the glicci property for toric ideals of graphs is using geometric vertex decomposability. Although Example \ref{ex: CM not GVD} cannot be shown to be glicci using geometric vertex decomposition, we can partially construct a geometric vertex decomposition for $I_G$, and when an obstruction is reached in the process, we will continue directly by defining basic links using the liaison techniques found in \cite{FKRS}.

\begin{qexample} \label{glicci not GVD}
    We show that the ideal $I_G \subseteq \mathbb{K}[E(G)]$ from \Cref{ex: CM not GVD} is glicci by combining geometric vertex decompositions allowing substitution with the polarization technique of \cite{FKRS}.
    \Cref{HKO GVD tree} illustrates our choice of geometric vertex decompositions.
    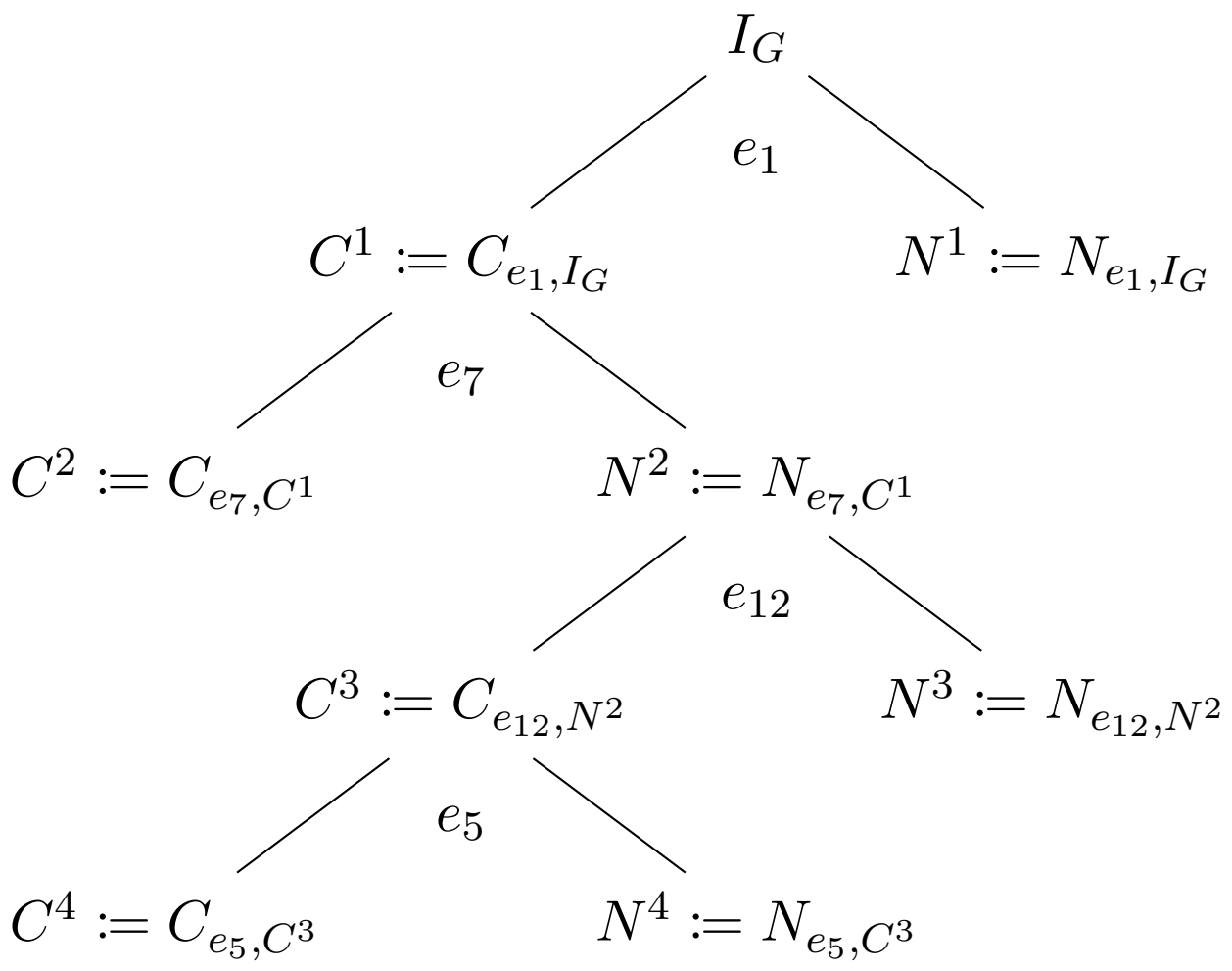
\begin{figure}
        \centering
        \begin{tikzpicture}
            \node (IG) at (0, 0) {$I_G$};

            \node (C1) at (-2, -1.5) {$C^1 \coloneqq C_{e_1, I_G}$};
            \node (N1) at (2, -1.5) {$N^1 \coloneqq N_{e_1, I_G}$};
            \draw (C1) -- (IG) -- (N1);
            \node at (0, -0.8) {$e_1$};

            \node (C2) at (-4, -3) {$C^2 \coloneqq C_{e_7, C^1}$};
            \node (N2) at (0, -3) {$N^2 \coloneqq N_{e_7, C^1}$};
            \draw (C2) -- (C1) -- (N2);
            \node at (-2, -2.3) {$e_7$};

            \node (C3) at (-2, -4.5) {$C^3 \coloneqq C_{e_{12}, N^2}$};
            \node (N3) at (2, -4.5) {$N^3 \coloneqq N_{e_{12}, N^2}$};
            \draw (C3) -- (N2) -- (N3);
            \node at (0, -3.8) {$e_{12}$};

            \node (C4) at (-4, -6) {$C^4 \coloneqq C_{e_5, C^3}$};
            \node (N4) at (0, -6) {$N^4 \coloneqq N_{e_5, C^3}$};
            \draw (C4) -- (C3) -- (N4);
            \node at (-2, -5.3) {$e_5$};
            
        \end{tikzpicture}
        \caption{A tree of geometric vertex decompositions allowing substitutions, starting from the toric ideal of the graph in \Cref{HKO graph}.}
        \label{HKO GVD tree}
    \end{figure}

    We first note that the ideals $N^1$ and $N^3$ are geometrically vertex decomposable, and that the ideals $C^2$ and $C^4$ are geometrically vertex decomposable allowing substitution.
    Indeed, generating sets for these ideals are as follows:
    \begin{align*}
        N^1 &\coloneqq \langle e_5e_7e_{11} - e_6e_9e_{12} ,\, e_2e_5e_9 - e_4e_8e_{10} \rangle, \\
        C^2 &\coloneqq \langle e_4 ,\, e_5e_{11} ,\, e_2e_5e_9 ,\, e_2e_9^2e_{12} \rangle, \\
        N^3 &\coloneqq \langle e_2e_5e_9 - e_4e_8e_{10} \rangle, \\ 
        C^4 &\coloneqq \langle e_4e_9 ,\, e_2e_9 ,\, e_4^2e_{10} \rangle.
    \end{align*}
    \Cref{prop: GVD hypersurface} guarantees that $N^3$ is geometrically vertex decomposable.
    For the ideal $N^1$, apply the same result to both of the ideals $\langle e_6e_9e_{12} \rangle$ and $\langle e_4e_8e_{10} \rangle$.
    The sum of these ideals is the initial ideal $\init_<(N^1)$ for an appropriate order, e.g., the order taking $e_4$ and $e_6$ lexicographically largest.
    It then follows that $N^1$ is geometrically vertex decomposable by invoking \cite[Theorem 2.9]{CDSRVT} and \cite[Proposition 2.14]{KR}.
    We leave it to the reader to verify that $C^2$ and $C^4$ are geometrically vertex decomposable allowing substitution by using the sequence of variables $e_2$, $e_5$, $e_9$ for $C^2$, and $e_9$, $e_{10}$ for $C^4$.

    We next claim that the ideal $N^4$ is glicci, yet it is not geometrically vertex decomposable allowing substitution.
    This ideal is given by
    \begin{equation*}
        N^4 = \langle e_4e_9 ,\, e_2e_9^2 ,\, e_4^2e_{10} \rangle.
    \end{equation*}
    First, for the claim that $N^4$ is not geometrically vertex decomposable allowing substitution, note that \Cref{gvd with sub <-> GB form} says that only $e_2$ and $e_{10}$ give rise to geometric vertex decompositions allowing substitution.
    Yet neither $N_{e_2, N^4}$ nor $N_{e_{10}, N^4}$ is unmixed, so neither ideal satisfies \Cref{recursive GVD sub}, and hence $N^4$ also does not.
    For the glicci claim, it follows from \cite[Theorem 3.10]{FKRS} that it suffices to show that the polarization of $N^4$ is glicci.
    This polarization is given by
    \begin{equation*}
        \mathcal P(N^4) = \langle e_4e_9 ,\, e_2e_9\tilde e_9 ,\, e_4\tilde e_4e_{10} \rangle
    \end{equation*}
    where $\tilde e_4$ and $\tilde e_9$ are new variables, so that $\mathcal P(N^4)$ is an ideal of $R[\tilde e_4, \tilde e_9]$.
    It is a straightforward computation to see that $\mathcal P(N^4)$ is geometrically vertex decomposable by using the ordering $e_4, e_9, e_2$.
    The result now follows after noting that geometric vertex decompositions allowing substitution give rise to $G$-links, as explained in the proof of \Cref{cor: GVDsub => CM}.

    Recall from \Cref{one-step gvds and isomorphisms of modules} and \Cref{elementary biliaisons are links} that each nondegenerate geometric vertex decomposition allowing substitution of $I$ with respect to $y$ links an ideal $I$ to $C_{y, I}$ in two steps.
    The arguments relating polarization and liaison in \cite{FKRS} use the language of basic double $G$-links, which are a special case of $G$-biliaisons \cite[Remark 1.13(3)]{GMN}.
    In particular, despite not being able to rely only on geometric vertex decomposability allowing substitution to show that $I_G$ is Cohen--Macaulay, it takes an even number of $G$-links to link $I_G$ to a complete intersection.
    We note this here because there are many properties that are preserved under an even number of links; see \cite{KMMRNP,NagelEven} for more on this topic.
\end{qexample}

\subsection{Tensor Products} \label{tensors}

When an ideal can be written as a sum of ideals $I+J$, with $I$ and $J$ generated by polynomials on disjoint sets of variables, then geometric vertex decomposability can be reduced to the decomposability of $I$ and $J$ separately. 
This allows for questions about geometrically vertex decomposability of a toric ideal $I_G$ to first assume that $G$ is connected. In the next theorem, we make use of the same setup as \cite{CDSRVT} to prove a similar result for geometric vertex decomposability allowing substitution. Define $R =\mathbb{K}[x_1,\ldots,x_n]$ and $S = \mathbb{K}[y_1,\ldots,y_m]$ and let $\varphi_R:R\rightarrow R\otimes S$ be the natural inclusion $f\mapsto f\otimes 1$. If $<$ is a monomial order on $R \otimes S :=R \otimes_{\mathbb{K}} S$, then $<$ induces a monomial order $<_R$ on $R$ where $m_1 <_R m_2$ if and only if $\varphi_R(m_1) < \varphi_R(m_2)$.  Similarly, we let $<_S$ denote the induced monomial order on $S$.

\begin{theorem}\label{thm: tensorproduct}
Let $I \subsetneq R =\mathbb{K}[x_1,\ldots,x_n]$ and 
$J \subsetneq S=\mathbb{K}[y_1,\ldots,y_m]$ be proper ideals and $\mathbb{K}$ be an algebraically closed field. Then $I$ and $J$ are geometrically vertex decomposable allowing substitution if and only if $(I+J)$ is geometrically vertex decomposable allowing substitution in $R \otimes S =\mathbb{K}[x_1,\ldots,x_n,y_1,\ldots,y_m]$.

\end{theorem}
\begin{proof}
The proof follows mutatis mutandis from \cite[Theorem 2.9]{CDSRVT} with the ideal $\langle y\rangle$ being replaced by $\langle y^d\rangle$ and ``geometrically vertex decomposable'' being replaced by ``geometrically vertex decomposable allowing substitution''. The cited results in that proof, including \cite[Corollary 2.8]{HNTT}, \cite[Lemma 2.8]{CDSRVT} and the use of the modular law do not require that $I$ and $J$ are radical ideals, and instead use the fact that $I$ and $J$ are defined using a disjoint set of variables. Note that \cite[Corollary 2.8]{HNTT} requires that $\mathbb{K}$ be an algebraically closed field.
\end{proof}

The requirement of \emph{proper} ideals in the above theorem is because of the following.
If $I \subseteq R$ is any ideal that is not geometrically vertex decomposable allowing substitution, and $J = \langle 1 \rangle \subseteq S$, then $I + J = \langle 1 \rangle \subseteq R\otimes S$, and this is geometrically vertex decomposable.
It is an interesting, and open, problem to determine when the toric ideal of a (connected) graph can be \emph{split} in this way, as a sum of smaller ideals in disjoint variables; see \cite{FHKVT,KT} for work in this direction.

As a consequence of \Cref{thm: tensorproduct}, we obtain the following, which is a generalization of \cite[Corollary 2.12]{CDSRVT}.

\begin{corollary}
Let $I \subseteq R =\mathbb{K}[x_1,\ldots,x_n]$ be a monomial ideal.
If $I$ is a complete intersection, then $I$ is geometrically vertex decomposable allowing substitution.
\end{corollary}
\begin{proof}
If $I = \langle m_1,\ldots,m_t\rangle$ where $m_1,\ldots,m_t$ are the minimal monomial generators, then the support of each monomial is pairwise disjoint since $I$ is a complete intersection. Then repeated uses of Theorem \ref{thm: tensorproduct} together with Theorem \ref{hypersurface gvd up to sub} proves the result.
\end{proof}
\begin{corollary}\label{cor: disjoint}
Suppose that $G = G_1 \sqcup G_2$ is the disjoint union of 
two finite simple graphs.  Then $I_G$ is geometrically vertex decomposable allowing substitution
in $\mathbb{K}[E(G)]$
if and only if $I_{G_1}$ and $I_{G_2}$ are geometrically
vertex decomposable allowing substitution in $\mathbb{K}[E(G_1)]$ and $\mathbb{K}[E(G_2)]$, respectively.     
\end{corollary}
\begin{proof}
Apply Theorem \ref{thm: tensorproduct} to $I_G = I_{G_1}+I_{G_2}$ in $\mathbb K[E(G)] \cong \mathbb K[E(G_1)] \otimes \mathbb K[E(G_2)]$.
\end{proof}

We now turn to weakly geometrically vertex decomposable ideals, possibly allowing substitution. Because the definition in the nondegenerate case requires that the $N$ ideal is radical, we require that both ideals in $I+J$ are radical in the case of allowing substitution since one of the two will appear in the $N$ ideal depending on the first variable chosen in the decomposition. Without substitution, both are already radical by \cite[Corollary 4.8]{KR}, so this assumption is superfluous. We also remind the reader that $I$ and $J$ being radical and weakly geometrically vertex decomposable allowing substitution does not imply weak decomposability without substitution (see Remark \ref{rem: GVDsub radical}).

\begin{theorem}\label{thm: weak tensor}
Let $I \subsetneq R =\mathbb{K}[x_1,\ldots,x_n]$ and 
$J \subsetneq S=\mathbb{K}[y_1,\ldots,y_m]$ be proper radical ideals where $\mathbb{K}$ is an algebraically closed field. Then $I$ and $J$ are weakly geometrically vertex decomposable (allowing substitution) if and only if $(I+J)$ is weakly geometrically vertex decomposable (allowing substitution) in $R \otimes S =\mathbb{K}[x_1,\ldots,x_n,y_1,\ldots,y_m]$.
\end{theorem}
\begin{proof}
Since $(R\otimes S)/(I+J)\cong R/I\otimes S/J$, then $I+J$ is radical and Cohen--Macaulay if and only if both $I$ and $J$ are radical and Cohen--Macaulay. The result follows from a similar proof to the previous tensor results. 
\end{proof}    

\begin{remark}
Since geometric vertex decomposability in each of its forms implies the glicci property by \Cref{cor: GVDsub => CM}, it is worth considering whether these results can be used to recover some known results in liaison theory, through a new lens. 
In \cite{MNglicci}, Theorems 1.1 and 1.3 show that under certain conditions, enlarging the space yields the glicci property (for example, and ideal $I\subset R[t]$ may be glicci, even if $I$ may not be glicci in $R$). 
Theorems \ref{thm: tensorproduct} and \ref{thm: weak tensor} above show that $I$ is (weakly) geometrically vertex decomposable (allowing substitution) in $R[t]$ if and only if it is decomposable in $R$, demonstrating that the techniques from this manuscript do not improve the situation if a larger space is considered.
\end{remark}

\subsection{A family of ideals that are not geometrically vertex decomposable} \label{nonGVD family}

In this section, we will construct an infinite family of graphs which are geometrically vertex decomposable allowing substitution but not geometrically vertex decomposable. This is an important indication that classifying Cohen--Macaulay toric ideals of graphs via geometric vertex decomposition will require extended versions such as those defined in earlier sections.

We will need the tensor product results from the previous subsection to  allow us to break down the question of the decomposability of a toric ideal of a graph into a question about certain subgraphs. This allows us to build up a large database of Cohen--Macaulay graphs which are not geometrically vertex decomposable (but are if allowing substitution) by gluing on bipartite graphs to a given graph.

More precisely, given a graph $G$, we can glue a disjoint bipartite graph $B$ to $G$ along a vertex by selecting some $v_G\in V(G)$ and $v_B\in V(B)$ and identifying the two vertices. That is, we define a new graph, denoted $G\star B$, constructed as a disjoint union of the two graphs modulo the relation where $v_G$ equals $v_B$: \[\bigslant{G \sqcup B}{v_G\sim v_B}.\]
More information on this operation, including specific examples, can be found in \cite[Section 5]{DSS}. The next result is also from the same work, and makes use of Theorem \ref{primitive gens form} above, and the structure of primitive closed even walks.

\begin{lemma}[{\cite[Proposition 5.5]{DSS}}]\label{lem: glue bipartite}
Let $G$ and $B$ be finite simple graphs such that $B$ is bipartite and $V(G)\cap V(B)=\emptyset$. Let $v_G\in V(G)$ and $v_B\in V(B)$, and form a new graph $G\star B$ by identifying $v_G$ and $v_B$. Then 
\[\mathcal{U}(I_{G\star B})=\mathcal{U}(I_G)\sqcup \mathcal{U}(I_B).\]
\end{lemma}

\begin{theorem}\label{thm: bipartite gluing}
Let $I_G\subset\mathbb{K}[E(G)]$ be a toric ideal of a finite simple graph $G$, and $B$ a bipartite graph such that $V(B)\cap V(G)=\emptyset$. Form a new graph $G\star B$ by gluing on $B$ to $G$ at a vertex. Then $I_{G\star B}$ is (weakly) geometrically vertex decomposable (allowing substitution) if and only if $I_G$ is (weakly) geometrically vertex decomposable (allowing substitution). 
\end{theorem}
\begin{proof}
By Lemma \ref{lem: glue bipartite}, $I_{G\star B} = I_G+I_B$ where $I_G$ and $I_B$ are defined on disjoint sets of edges. By Theorems \ref{thm: tensorproduct} and \ref{thm: weak tensor}, and by \cite[Theorem 2.9]{CDSRVT},  $I_{G\star B}$ is (weakly) geometrically vertex decomposable (allowing substitution) in $\mathbb{K}[E(G\star B)]$ if and only if $I_G$ and $I_B$ are in $\mathbb{K}[E(G)]$ and $\mathbb{K}[E(B)]$ respectively. By \cite[Theorem 5.8]{CDSRVT}, $I_B$ is geometrically vertex decomposable, which means that it is also (weakly) geometrically vertex decomposable (allowing substitution). The result follows.
\end{proof}

Corollary \ref{cor: disjoint} shows that when considering whether a toric ideal $I_G$ is geometrically vertex decomposable allowing substitution, we can assume that $G$ is connected. Can we also assume that $G$ is $2$-connected? That is, can we assume that $G$ does not contain any bridges? If the next conjecture is true, then when considering the decomposability of $I_G$, we can assume that $G$ has no bridges (that is, it is $2$-edge connected). 

\begin{conjecture}\cite[Conjecture 2.0.8]{CzerniakNachman}\label{con: connected by bridge}
Assume that $G_1$ and $G_2$ are disjoint finite simple graphs. Form a new graph from $G_1$ and $G_2$ by connecting any vertex of $G_1$ and any vertex of $G_2$ by a path $P_k$ of length $k\geq 1$. The resulting graph is geometrically vertex decomposable allowing substitution if and only if both $G_1$ and $G_2$ are geometrically vertex decomposable allowing substitution.
\end{conjecture}

This conjecture requires substitution; the analogous statement for geometric vertex decomposability (without substitution) is false.
For example, let $G$ be the graph obtained by connecting two triangles by a path of length two.
The toric ideal of $I_G$ is principal, but neither term of the generator is squarefree.
 
\begin{proposition}
Conjecture \ref{con: connected by bridge} is true if either $G_1$ or $G_2$ is bipartite. 
\end{proposition}
\begin{proof}
The path $P_k$ glued on to a bipartite $G_i$ is still bipartite, so the result follows immediately from Theorem \ref{thm: bipartite gluing}.
\end{proof}

\Cref{con: connected by bridge} and the next theorem were first included in a master's thesis \cite{CzerniakNachman} supervised by the second author. 
We have provided a more direct proof of the following theorem, which makes use of Theorem \ref{thm: bipartite gluing}.
This theorem gives rise to an infinite family of graphs whose toric ideals are geometrically vertex decomposable allowing substitution, but not geometrically vertex decomposable.

\begin{theorem} \label{double path walking}
Let $G$ be the graph of a primitive closed even walk of type \eqref{nonsquarefree PCEwalk} from \Cref{primitive gens form} where $W_1$ is a path of length at least two and $W_2$ is the same path in reverse order. Let $B$ be a bipartite graph such that $V(G)\cap V(B)=\emptyset$. Then $G\star B$ is geometrically vertex decomposable allowing substitution but not geometrically vertex decomposable. 
\end{theorem}
\begin{proof}
By Theorem \ref{thm: bipartite gluing}, $I_{G\star B}$ is geometrically vertex decomposable (allowing substitution) if and only if $I_G$ is. The result follows from Proposition \ref{prop: GVD hypersurface} and Theorem \ref{hypersurface gvd up to sub} applied to $I_G$ after noticing that the generator corresponding to a primitive closed even walk of type \eqref{nonsquarefree PCEwalk} from \Cref{primitive gens form} is not squarefree.
Indeed, let $e$ be an edge of the walk $W_1$ of the primitive closed even walk $w = (C_1, W_1, C_2, W_2)$, where our notation is as in \Cref{primitive gens form}.
The edge $e$ appears in both $W_1$ and $W_2$, and the parity of its occurrence in $W_1$ is the same as that in $W_2$.
Consequently, the variable corresponding to $e$ in $I_G$ appears with degree at least two.
\end{proof}

We conclude this subsection by discussing a method to produce infinitely many ideals which are geometrically vertex decomposable allowing substitution from a single ideal which is geometrically vertex decomposable. Let $\mathcal{F}_{sub}$ the set of ideals of $R=\mathbb{K}[x_1, \ldots, x_n]$ that are geometrically vertex decomposable allowing substitution. We will define a partial order on $\mathcal{F}_{sub}$ using the $\psi_\alpha$ maps from Section \ref{sec: compatible GVD}. Recall that for any $\alpha = (\alpha_1, \ldots, \alpha_n) \in \mathbb Z^n_{> 0}$ we can define 
\begin{equation*}
    \psi_{\alpha}:\mathbb{K}[x_1, \ldots, x_n] \rightarrow \mathbb{K}[x_1, \ldots, x_n] 
    \quad\text{by}\quad
    x_i\mapsto x_i^{\alpha_i}.
\end{equation*}
Given $I,J\in \mathcal{F}_{sub}$, we will say that $I\prec J$ if there exists an  $\alpha\in\mathbb{Z}_{>0}^n$ such that the $J=\psi_\alpha(I)R$. As an immediate consequence to \Cref{thm: extension GVD}, we get that any geometrically vertex decomposable ideal is a predecessor (with respect to $\prec$) to infinitely many ideals which are geometrically vertex decomposable allowing substitution. Therefore, most ideals which are geometrically vertex decomposable allowing substitution are not geometrically vertex decomposable.

\begin{corollary}\label{cor: prob GVD}
Let $\mathcal{F}_{sub}$ be the set of all ideals of $\mathbb{K}[\mathbf{x}]$ which are geometrically vertex decomposable allowing substitution. Let $X$ be chosen uniformly at random from $\mathcal{F}_{sub}$. Then the probability that $X$ is geometrically vertex decomposable is $0$. 
That is, 
\[
    P \big(X \text{ is geometrically vertex decomposable} \mid X \in \mathcal F_{sub} \big) = 0.
\]
\end{corollary}

\begin{proof}
Let $\mathcal{F}_{GVD}\subset \mathcal{F}_{sub}$ be the set of ideals which are geometrically vertex decomposable.
Let $\mathcal{F}_{GVD}^{min}$ be the set of ideals of $\mathcal{F}_{GVD}$ which can not be obtained from any other ideal of $\mathcal{F}_{GVD}$ using some $\psi_\alpha$ (i.e., those ideals whose greatest common divisor between exponents of each instance of $x_i$ in their reduced Gr\"obner basis is 1 for all $i$). 
Let $\psi(\mathcal{F}^{min}_{GVD})$ be the set image closures of images of elements of $\mathcal{F}^{min}_{GVD}$ under $\psi_\alpha$ for some $\alpha$. Then $\mathcal{F}_{GVD}\subset \psi(\mathcal{F}^{min}_{GVD})$ and there is a bijection between $\psi(\mathcal{F}^{min}_{GVD})$ and $\mathcal{F}^{min}_{GVD}\times \mathbb{Z}_{>0}^n$, so $\psi(\mathcal{F}^{min}_{GVD})$ can be partitioned with each set contained a unique element of $\mathcal{F}^{min}_{GVD}$.

For a fixed $I\in \mathcal{F}^{min}_{GVD}$, there are at most $2^n$ many ideals $J$ such that $I\prec J$, since being geometrically vertex decomposable requires that an ideal be squarefree in a selected variable, by \Cref{one step gvd iff squarefree}. Therefore, for any $K \in \mathbb Z_{>0}$ and any $\alpha\in \{1, 2, \ldots, K \}^n$, the ratio of ideals $J$ (with $I\prec J$) which are geometrically vertex decomposable compared to not decomposable is $\frac{2^n}{K^n}$, which goes to $0$ as $K\rightarrow\infty$. The result follows.
\end{proof}

Not all chains in $\mathcal{F}_{sub}$ have a minimal element which is geometrically vertex decomposable. For instance, the ideal $I=\langle y^2+y \rangle$ is geometrically vertex decomposable allowing substitution, but not geometrically vertex decomposable, and $\psi_\alpha$ will not improve the situation. 
It would be interesting to classify which ideals are geometrically vertex decomposable allowing substitution but not related to a geometrically vertex decomposable representative.

\subsection{Toric Ideals of Weighted Oriented Graphs} \label{weighted toric ideals}

Given a weighted oriented graph $\mathcal D$, with strictly positive integer weights $\mathbf{w}=(w_1,\ldots, w_k)$ on the vertices $V(\mathcal D)=\{v_1,\ldots v_k\}$, we define a toric ideal $I_{\mathcal D}$ as the kernel of the map $\varphi_{\mathcal D}:\mathbb K[E(\mathcal D)] \to \mathbb K[V(\mathcal D)]$ of $\mathbb K$-algebras by $(x_j, x_k) \mapsto x_jx_k^{w_k}$ where $(x_j,x_k)$ is a directed edge from $x_j$ to $x_k$. 
These ideals were studied in \cite{BKLO}, and pose significantly more difficulty compared to toric ideals of simple graphs. Indeed, small perturbations in the orientation of edges or the entries of $\mathbf{w}$ with the same underlying graph $\mathcal D$ yield drastically different generators for $I_{\mathcal D}$. For instance, \cite[Example 6.2]{BKLO} shows what happens to the generating set when the orientation of even one edge is flipped. The added complexity of this setup allows for a more robust application to other fields like Reed-Solomon and Reed-Muller error-correcting codes \cite{MBPV}. However, the scarcity of results regarding generators, Gr\"obner bases, and other basic algebraic properties make applying geometric vertex decomposability to this setting difficult at this time. 

What is clear is that the generators involved are rarely squarefree -- indeed, unlike the simple graph case, the primitive generators don't need to have exponents bounded above by 2. This speaks to the need for allowing substitution in order to discuss geometric vertex decomposability in this setting. We start with an example. 

\begin{qexample}
    Let $\mathcal D$ be the weighted oriented graph denoted by $\mathcal D_2$ in  \cite[Example 6.2]{BKLO}, whose toric ideal is given by
    \begin{equation*}
        I_{\mathcal D} = \langle e_7^2e_9-e_8e_{10}^2,e_1e_3^4e_5^3-e_2^2e_4^3e_6^3\rangle.
    \end{equation*}
    Using \Cref{thm: tensorproduct} and \Cref{hypersurface gvd up to sub}, the ideal $I_{\mathcal D}$ is geometrically vertex decomposable allowing substitution, and hence $I_{\mathcal D}$ is a Cohen--Macaulay and glicci ideal by \Cref{cor: GVDsub => CM}.
    Notice however that $I_{\mathcal D}$ is not geometrically vertex decomposable (without allowing substitution), e.g., by applying \cite[Theorem 2.9]{CDSRVT} and \Cref{one step gvd iff squarefree}.

    The graph $\mathcal D_1$ from \cite[Example 6.2]{BKLO} is related to $\mathcal D = \mathcal D_2$ by swapping the orientation of a single edge.
    The weighted oriented toric ideal associated to $\mathcal D_1$ is not geometrically vertex decomposable in any sense, as it is not even Cohen--Macaulay.
    (Note that, in contrast, the ideal $I_{\mathcal D}$ is a complete intersection.)
    This underscores the additional subtlety in the weighted oriented setting.
\end{qexample}

The following theorem characterizes when a weighted oriented toric ideal is principal.
Following \cite{BKLO}, we say that a weighted oriented cycle is \textbf{balanced} if it is an even cycle and if the product of the diagonal entries in its weighted adjacency matrix equals the product of its nonzero off-diagonal entries.
Note that for this definition, we require all weights to be strictly positive.

\begin{corollary}
Let $\mathcal{D}$ be weighted oriented graph which is either

\begin{enumerate}
    \item a balanced unicyclic graph, or
    \item a graph with exactly two oriented cycles connected by either a vertex or a path such that at most one of those cycles is balanced, or
    \item a graph with exactly three cycles such that the intersection of any two of the cycles is a connected path and at most one of those cycles is balanced.
\end{enumerate}

Then $I_{\mathcal{D}}$ is geometrically vertex decomposable allowing substitution.
\end{corollary}
\begin{proof}
By \cite[Theorem 6.1]{BKLO}, these are exactly the cases in which $I_{\mathcal{D}}$ is principal, so the result follows by Theorem \ref{hypersurface gvd up to sub}.
\end{proof}

\subsection{Squarefree Degeneration}\label{sec: squarefree}

In this section, we will take a slight detour from using the full generality of geometric vertex decomposability allowing substitution.
Instead we revisit our previous work with Rajchgot and Van Tuyl \cite{CDSRVT} on geometric vertex decomposition and squarefree degeneration for toric ideals of graphs. 
We have seen that using geometric vertex decomposition to help classify Cohen-Macaulay toric ideals of graphs requires us to consider cases where there is no squarefree degeneration. Recall that \Cref{ex: CM not GVD} showed that this classification cannot be done only using geometric vertex decomposability and its extended versions. It may however be possible when $I_G$ possesses a squarefree degeneration.

Let $I_G$ be the toric ideal of the (finite simple) graph $G$, defined in the polynomial ring $R=\mathbb K[E(G)]$. Suppose that $<$ is a lexicographic monomial order on $R$ such that $\init_<(I_G)$ is a squarefree monomial ideal. Recall that a monomial ideal minimally generated as $\langle m_1,\ldots, m_r\rangle$ is squarefree if $e_i^2$ does not define any $m_j$ for any $i$ or $j$. 

We conjectured in \cite[Conjecture 6.1]{CDSRVT} that if $\init_<(I_G)$ is squarefree, then $I_G$ is geometrically vertex decomposable. A framework for checking the conjecture was also provided in \cite{CDSRVT}, but the approach we gave would prove a stronger result than the stated conjecture. In particular, if the setup is correct, then \emph{any} lexicographic monomial order $<$ such that $\init_<(I_G)$ is squarefree would yield a $<$-compatible geometric vertex decomposition \cite[Definition 2.11]{KR} of $I_G$. The next example shows that this phrasing is not correct.

\begin{qexample}
    Consider the graph $G$ given in \Cref{fig: squarefree but not compatibly GVD}.
    The toric ideal of $G$ is 
    \begin{equation*}
        I_G = \langle e_1e_6e_7 - e_2e_3e_4, e_1e_6e_8 - e_2e_5e_8, e_4e_8 - e_5e_7\rangle
    \end{equation*}
    The given generating set is a universal Gr\"obner basis for $I_G$ (see for instance \cite[Proposition 10.1.9]{Villarreal} or \cite[Algorithm 7.2]{Sturmfels}).
    Fix the lexicographic order $<$ defined by $e_1 > e_2 > e_3 > \cdots > e_8$.
    Then the initial ideal $\init_<(I_G) = \langle e_1e_6e_7, e_1e_6e_8, e_4e_8 \rangle$ is squarefree.
    In contrast, the geometric vertex decomposition of $I_G$ with respect to $e_1$ yields $C_{e_1,I_G} = \langle e_6e_7, e_6e_8, e_4e_8 - e_5e_7 \rangle$.
    The largest variable appearing in $C_{e_1, I_G}$ with respect to $<$ is $e_4$.
    Yet $N_{e_4, (C_{e_1,I_G})} = \langle e_6 \rangle \cap \langle e_7, e_8 \rangle$ is not unmixed and consequently, $I_G$ is not $<$-compatibly geometrically vertex decomposable. 
    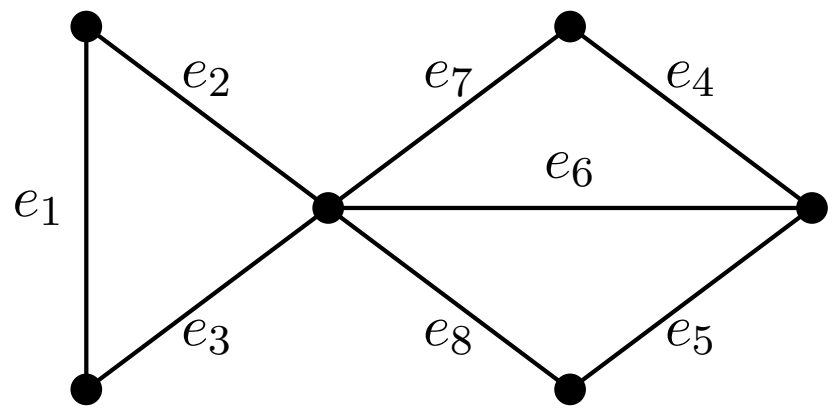
\begin{figure}
    \centering
    \begin{tikzpicture}[thick, main/.style={draw, circle, fill=black}, scale=0.4, every node/.style={scale=0.5}]

        \node[main] (1) at (0, 0) {};
        \node[main] (2) at (0, 6) {};

        \node[main] (3) at (4, 3) {};

        \node[main] (4) at (8, 0) {};
        \node[main] (5) at (8, 6) {};
        \node[main] (6) at (12, 3) {};
        
        \draw (1) -- (2) node [midway, left, scale=2] {$e_1$};
        \draw (2) -- (3) node [midway, above, scale=2] {$e_2$};
        \draw (1) -- (3) node [midway, below, scale=2] {$e_3$};

        \draw (5) -- (6) node [midway, above, scale=2] {$e_4$};
        \draw (4) -- (6) node [midway, below, scale=2] {$e_5$};
        
        \draw (3) -- (6) node [midway, above, scale=2] {$e_6$};
        \draw (3) -- (5) node [midway, above, scale=2] {$e_7$};
        \draw (3) -- (4) node [midway, below, scale=2] {$e_8$};
    \end{tikzpicture}
    \caption{A graph whose toric ideal $I_G$ is such that $\init_<(I_G)$ is squarefree but $I_G$ is not $<$-compatibly geometrically vertex decomposable for a lexicographic term order $<$.}
    \label{fig: squarefree but not compatibly GVD}
\end{figure}
\end{qexample}

All of our examples of geometrically vertex decomposable $I_G$ have also had a lexicographic squarefree degeneration. The converse has also been true. In fact, every $I_G$ which had a lexicographic squarefree degeneration was $<$-compatibly geometrically vertex decomposable for some lexicographic $<$. 
We checked this in \emph{Macaulay2} for approximately 6000 graphs with between 8 to 13 edges.

\begin{conjecture}[Weak Version] \label{conj: squarefree weak}
Let $G$ be a finite simple graph with toric ideal $I_G\subset \mathbb K[E(G)]$. Then $I_G$ is geometrically vertex decomposable if and only if there is a lexicographic term order $<$ such that $\init_<(I_G)$ is squarefree.
\end{conjecture}

\begin{conjecture}[Strong Version] \label{conj: squarefree strong}
Let $G$ be a finite simple graph with toric ideal $I_G\subset \mathbb K[E(G)]$. Then $I_G$ is $\prec$-geometrically vertex decomposable with respect to $\prec$ if and only if there is some lexicographic term order $<$ such that $\init_<(I_G)$ is squarefree.
\end{conjecture}

The strong version of this conjecture might seem a bit strange at first glance. Why would finding a monomial order $<$ for which $\init_<(I_G)$ is squarefree but for which $I_G$ is not $<$-compatibly decomposable imply that there is some other order $\prec$  that does work? Recall that if $\init_<(I_G)$ is squarefree, then $I_G$ is normal. Furthermore, by \cite[Corollary 2.3]{OhsugiHibiNormal}, we know that $I_G$ is normal if and only if $G$ satisfies the odd-cycle condition of Fulkerson, Hoffman, and McAndrew \cite{FHM}: Any two vertex disjoint odd cycles in $G$ should be connected by some edge of $G$. Therefore, having any order $<$ for which $\init_<(I_G)$ is squarefree is enough to impose a graph-theoretic structure on $G$, and we believe that this graph structure is also enough to produce another admissible order $\prec$ which can be used to define a $\prec$-compatible geometric vertex decomposition of $I_G$. 

To conclude this section, we will consider some special cases where a squarefree degeneration implies geometric vertex decomposability (not just for toric ideals of graphs). Before this, we discuss some implications should either \Cref{conj: squarefree weak} or \Cref{conj: squarefree strong} be shown to be true, which underlines the need to consider non-sqaurefree degeneration and geometric vertex decomposability allowing substitution.

\begin{remark}
If Conjecture \ref{conj: squarefree weak} or \ref{conj: squarefree strong} is true, then the following are also true:

\begin{enumerate}
    \item Any toric ideal $I_G$ with a lexicographic squarefree degeneration is Cohen--Macaulay, providing an alternate proof of \cite[Proposition 13.15]{Sturmfels}.
    \item If $I_G$ is (weakly) geometrically vertex decomposable (allowing substitution) but not geometrically vertex decomposable, then $\init_<(I_G)$ is not squarefree for all lexicographic monomial orders $<$. The same conclusion holds if $I_G$ is Cohen-Macaulay but not geometrically vertex decomposable.
    \item If $I_G$ is the toric ideal of a \emph{gap-free} graph, then $I_G$ is geometrically vertex decomposable by \cite[Theorem 3.9]{DAli}.
\end{enumerate}
\end{remark}

\subsubsection{Squarefree degeneration in general and special cases}

Unlike the toric ideal of a graph setting, it is clear that ideal $I\subset\mathbb{K}[x_1,\ldots, x_n]$ which possesses a squarefree degeneration is not necessarily geometric vertex decomposability.
For example, take any squarefree monomial ideal corresponding to a simplicial complex that is not vertex decomposable.
There are some special cases where the implication does hold.  

\begin{theorem}
Let $I\subset R=\mathbb{K}[x_1,\ldots, x_n]$ be an ideal, and $<$ be a lexicographic monomial order on $R$. Suppose that $\init_<(I)$ is squarefree. Then $I$ is geometrically vertex decomposable if:

\begin{itemize}
\item $n=1,2$, or
\item $n=3$ and $I$ is unmixed, or
\item $\height(I)=2$ and $I$ is unmixed.
\end{itemize}
\end{theorem}
\begin{proof}
The $n=1$ case follows from \cite[Lemma 2.6(1)]{CDSRVT}. If $n=2$, then the only monic squarefree monomials in $R$ are $x_1, x_2$ and $x_1x_2$. Hence, the only squarefree monomial ideals in $R$ are $\langle x_1\rangle, \langle x_2\rangle, \langle x_1x_2\rangle,$ or $\langle x_1,x_2\rangle$. Each of these is $<$-compatibly vertex decomposable for any of the two monomial orders $<$ on $R$, proving the result by \cite[Proposition 2.14]{KR}.

Next suppose that $n=3$ and $I$ is unmixed. Suppose that $<$ is $y$-compatible (and in particular, $I$ is squarefree in $y$ by the assumptions). Then the contractions of $N_{y,I}$ and $C_{y,I}$ are defined using two variables, so are geometrically vertex decomposable by the above. 

Finally, suppose that $\height(I)=2$ and $I$ is unmixed for arbitrary $n$. Suppose that $<$ is $y$-compatible so that $I$ is squarefree in $y$. If $y$ defines a nondegenerate geometric vertex decomposition, then by \Cref{thm: GVDsub properties}\eqref{height formula}, $C_{y,I}$ is equidimensional with height 2, and $N_{y,I}$ has height 1. Furthermore, both $C_{y,I}$ and $N_{y,I}$ have a squarefree degeneration by \cite[Theorem 2.1(a)]{KMY}, and so each is radical (this implies that $C_{y,I}$ is unmixed since it is also equidimensional). Then $N_{y,I}$ is geometrically vertex decomposable by Proposition \ref{prop: GVD hypersurface}. By induction on $n$, $C_{y,I}$ is also geometrically vertex decomposable. The degenerate cases are dealt with similarly.
\end{proof}

\appendix
\section{Updates to the package GeometricDecomposability} \label{GVD code updates}

The GeometricDecomposability package \cite{CVT} for {\em Macaulay2} \cite{M2}, written by the first author and Adam Van Tuyl, implements methods to compute geometric vertex decompositions and test for the geometric vertex decomposability property and its variants.
In this appendix we briefly describe the updates to the package implemented as part of the present project.
These updates both extend the original functionality and provide a speed-up in execution time.
The efficiency improvements we outline have already been included in the shipping version of \emph{Macaulay2}, while the new functionality will be included in the next version.

Our main new functionality added is support for geometric vertex decompositions allowing substitution.
The optional parameter {\tt AllowSub} can be passed to many of the functions involving geometric vertex decompositions and their recursive variants.

\begin{qexample}
    Consider the ideal $I = \langle xz^3 - wy^2 \rangle \subseteq \mathbb K[x, y, z, w]$.
    By \Cref{gvd with sub <-> GB form}, $I$ does not admit a geometric vertex decomposition with respect to $y$.
    This can be verified in {\em Macaulay2}.
\begin{verbatim}
    i1 : needsPackage "GeometricDecomposability";
    i2 : R = QQ[x, y, z, w];
    i3 : I = ideal(x*z^3 - w*y^2);
    i4 : oneStepGVD(I, y);
    o4 = (false, ideal w, ideal ())
\end{verbatim}
    The output {\tt o4} is a tuple, the second and third entries are the ideals $C_{y, I}$ and $N_{y, I}$, respectively, where {\tt ideal ()} denotes the zero ideal.
    The {\tt false} indicates that we do not have a geometric vertex decomposition; that is, 
    $\init_y(I) \neq C_{y, I} \cap (N_{y, I} + \langle y \rangle)$.

    We now ask: Which variables give rise to a geometric vertex decomposition of $I$ allowing substitution?
    \Cref{hypersurface gvd up to sub} guarantees that all variables satisfy this condition, and we check this in {\em Macaulay2} as follows.
\begin{verbatim}
    i5 : findOneStepGVD(I, AllowSub=>true);
    o5 = {x, y, z, w}
\end{verbatim}
    We can also see that $I$ is geometrically vertex decomposable allowing substitution, but not geometrically vertex decomposition.
\begin{verbatim}
    i6 : isGVD(I, AllowSub=>true)
    o6 = true 
    i7 : isGVD I
    o7 : false
\end{verbatim}
\end{qexample}

The {\tt AllowSub} option is also available for use with the functions {\tt isLexCompatiblyGVD} and {\tt isWeaklyGVD}, corresponding respectively to $<$-compatibly geometrically vertex decomposable and weakly geometrically vertex decomposable.

In addition to the new functionality in the {\tt AllowSub} parameter, we have made improvements to the code that reduce computation time.
We describe these changes after the following example which illustrates this reduction.

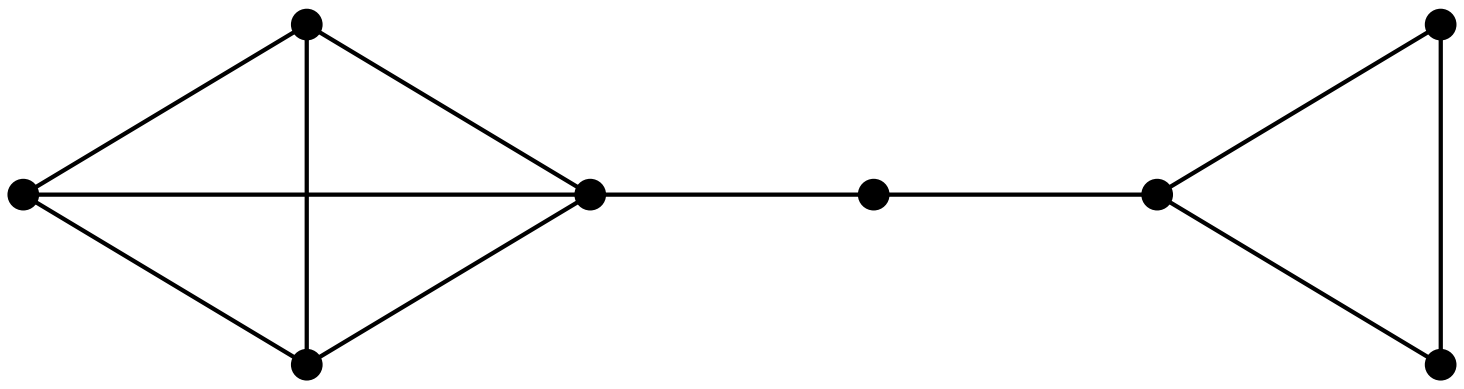
\begin{figure}
    \centering
    \begin{tikzpicture}[thick, main/.style={draw, circle, fill=black}, scale=1.5, every node/.style={scale=0.5}]
    
    	\node[main] (1) at (-2.5, 0) {};
    	\node[main] (2) at (-1.25, 0.75) {};
    	\node[main] (3) at (-1.25, -0.75) {};
    	\node[main] (4) at (0,0) {};
    	
    	\node[main] (5) at (1.25,0) {};
    	\node[main] (6) at (2.5,0) {};
    	\node[main] (7) at (3.75, 0.75) {};
    	\node[main] (8) at (3.75, -0.75) {};
    	
    	\draw (1) -- (2) node [midway, above left, scale=1.5] {};
    	\draw (1) -- (3) node [midway, below left, scale=1.5] {};
    	\draw (2) -- (3) node [near start, left, scale=1.5] {};
    	\draw (1) -- (4) node [near end, below left, scale=1.5] {};
    	\draw (2) -- (4) node [midway, above right, scale=1.5] {};
    	\draw (3) -- (4) node [midway, below right, scale=1.5] {};
    	\draw (4) -- (5) node [midway, above, scale=1.5] {};
    	\draw (5) -- (6) node [midway, above, scale=1.5] {};
    	\draw (6) -- (7) node [midway, above left, scale=1.5] {};
    	\draw (6) -- (8) node [midway, below left, scale=1.5] {};
    	\draw (7) -- (8) node [midway, right, scale=1.5] {};
    \end{tikzpicture}
    \caption{A $K_4$ and $K_3$ joined by a path of length 2.}
    \label{K4--K3 graph}
\end{figure}

\begin{qexample}
    Consider the toric ideal $I$ of the graph in \Cref{K4--K3 graph}.
    In our {\tt isGVD I} computations, the original version of the {\tt GeometricDecomposability} package took an average of 7 minutes, 53 seconds\footnote{
    These computations were run on a MacBook Pro with an M1 Pro chip.
    }
    to see that $I$ is not geometrically vertex decomposable.
    After our improvements, the same computation took an average of 23 seconds.
\end{qexample}

We now describe the changes that have led to this reduction in computation time.
We focus on {\tt isGVD}, but we have similar improvements for both {\tt isLexCompatiblyGVD} and {\tt isWeaklyGVD}.
In the function {\tt isGVD}, we first compute one-step geometric vertex decompositions with respect to the variables that are squarefree in the given generating set, followed by the remaining variables.
Those that are squarefree in the generators necessarily give rise to a geometric vertex decomposition, using \Cref{one step gvd iff squarefree} and the observation that degrees of variables only (weakly) decrease in Buchberger's algorithm.
This ordering prioritizes Gr\"obner basis computations for variables that we know {\em a priori} will give a geometric vertex decomposition, compared to those that may or may not.

Next, we have two changes regarding Cohen--Macaulay computations in {\tt isGVD} for homogeneous ideals.
In this function, the default behaviour is to check the Cohen--Macaulay property at each step of the recursion, because of \cite[Corollary 4.5]{KR}. 
(This can be disabled by setting {\tt CheckCM=>false}.)
That is, if an ideal is encountered that is not Cohen--Macaulay, it is not geometrically vertex decomposable, and we need not continue with the computations on the present branch of the recursion.
We now check the Cohen--Macaulay property by comparing projective dimension and codimension, which is equivalent to the depth definition by the Auslander--Buchsbaum formula.
Our second check is to bypass checking the unmixed property, when the stronger Cohen--Macaulay property has already been checked.

In the simplicial complex case, the Cohen--Macaulay property is preserved under taking links \cite[Theorem 1]{Reisner}, but not under taking deletions.
Using this as a heuristic, we now check whether the $N_{-,-}$ ideals---corresponding to the deletion---are geometrically vertex decomposable, and then the corresponding $C_{-, -}$ ideals.

Lastly, we introduce the argument {\tt UniversalGB} which allows the user to specify that the given generators for their ideal form a universal Gr\"obner basis.
The result of \Cref{thm: GVDsub properties}\eqref{universal GB} then allows the package to avoid computing any Gr\"obner bases.
There are cases where universal Gr\"obner bases are known, for instance, in the case of toric ideals of graphs, an algorithm is given in \cite[Algorithm 7.2]{Sturmfels}.

\end{document}